\documentclass[12pt]{amsart}
 \usepackage[utf8]{inputenc}
 \usepackage[english]{babel}
 
 \usepackage{graphicx}
 \usepackage{tikz}
 \usetikzlibrary{decorations.markings}
 \usetikzlibrary{positioning, 
                quotes}
 \usepackage{amsthm}
 \usepackage{amssymb}
 \usepackage{amsfonts}
 \usepackage{amsmath}
 \usepackage{mathtools}
\usepackage{mathrsfs}  
 \usepackage{yfonts}
 \usepackage{xcolor}
 \usepackage[all]{xy}
 \usepackage{enumerate}
 \usepackage{stmaryrd}
 \usepackage{pdfpages}
 \usepackage{bm}
  \usepackage{ dsfont }

 \usepackage[margin=30mm,paperwidth=216mm, paperheight=303mm]{geometry}

 \usepackage[pdfborderstyle={/S/U/W 1}]{hyperref} 
 
\usepackage[backend=biber,style=alphabetic, maxbibnames=99]{biblatex}
\theoremstyle{plain}
\newtheorem{thm}{Theorem}[section]
\newtheorem*{thm*}{Theorem}

\newtheorem*{satz*}{Satz}
\newtheorem{prop}[thm]{Proposition}
\newtheorem*{prop*}{Proposition}
\newtheorem{lem}[thm]{Lemma}
\newtheorem*{lem*}{Lemma}
\newtheorem{cor}[thm]{Corollary}
\newtheorem*{cor*}{Corollary}
\newtheorem{con}[thm]{Conjecture} 
\newtheorem*{con*}{Conjecture}

\theoremstyle{definition}
\newtheorem{defi}[thm]{Definition}
\newtheorem*{defi*}{Definition}

\theoremstyle{remark}
\newtheorem{rem}[thm]{Remark}
\newtheorem*{rem*}{Remark}

\newtheorem*{example*}{Example}

\numberwithin{equation}{section}

\newcommand{\bs}{\backslash}

\newcommand{\QQ}{\mathbb{Q}}
\newcommand{\RR}{\mathbb{R}}
\newcommand{\CC}{\mathbb{C}}
\newcommand{\ZZ}{\mathbb{Z}}
\newcommand{\NN}{\mathbb{N}}

\newcommand{\HH}{\mathbb{H}}

\newcommand{\smallabcd}{\begin{psmallmatrix}a&b\\c&d\end{psmallmatrix}}

\newcommand{\dd}{\mathrm{d}}

\newcommand{\volN}{\vol(N)}
\newcommand{\volD}{\vol(D)}

\newcommand{\GammaN}{\Gamma_0(N)}
\newcommand{\GammaD}{\Gamma_0(D)}

\newcommand\sumst{\mathop{{\sum}^\ast}\limits}

\newcommand{\mods}[1]{\,\left(\mathrm{mod}\,{#1}\right)}

\renewcommand{\geq}{\geqslant}
\renewcommand{\leq}{\leqslant}

\DeclareMathOperator{\reg}{reg}

\DeclareMathOperator{\spec}{spec}
\DeclareMathOperator{\vol}{vol}
\DeclareMathOperator{\sym}{sym}

\DeclareMathOperator*{\res}{res}
\DeclareMathOperator{\dist}{dist}

\DeclareMathOperator*{\Sing}{Sing}
\DeclareMathOperator*{\CT}{CT}
\DeclareMathOperator{\sqf}{sf}

\begin{document}

\date{\today}
\title{Modular symbols in arithmetic progressions and the squarefree case}
\author{Svenja zur Verth}

\begin{abstract}
Motivated by conjectures of Mazur, Rubin and Stein, the distribution of modular symbols has received considerable attention in recent years. Notably Petridis and Risager established their normal distribution on average over all denominators. In this work we restrict this average to squarefree denominators and prove that the modular symbols remain normally distributed. To this end, we compute the moments in arithmetic progressions with explicit dependency on the modulus. We furthermore compute the first two coefficients for all even moments and the full main term of the fourth moment explicitly. 
\end{abstract}
\maketitle

\setcounter{tocdepth}{1}
\tableofcontents

\section{Introduction}

Let $D$ be squarefree and $f\in S_2(\GammaD)$ be a newform. For $1\leq a\leq c$ and $(a,c)=1$ we consider the associated "real"\footnote{We use the same normalization as in \cite{PetRis}.} modular symbol defined as 
$$\langle a/c \rangle := 2\pi i \int_{i\infty}^{\frac ac}\Re(f(z)\, \dd z).$$

Originally introduced as a tool to compute modular forms, modular symbols have since become of independent interest through their connection to $L$-values.
Using the integral representation of additive twists, one sees that
$$L(f\otimes e(a/c),1/2)=2\pi i \int_{i\infty}^{\frac ac}f(z)\, \dd z .$$
Furthermore, a theorem of Birch and Stevens (see for example \cite{MazRub}, Thm. 2.3) relates them to the central values $L(f\otimes\chi,1/2)$ of multiplicative twists by Dirichlet characters $\chi$ modulo $c$.
Questions about twisted $L$-values, such as their non-vanishing, therefore translate into questions about modular symbols. 

Like $L$-values, modular symbols are hard to study individually. Information can nevertheless be obtained by studying their statistical behaviour, for instance the distribution of $\langle a/c\rangle$ as $a$ varies modulo $c$.
Mazur and Rubin conjecture that these values are asymptotically normally distributed. More precisely, in \cite{MazRub}, Conj. 5.3 they state the following. 
\begin{con}[Mazur, Rubin]\label{conj Mazur rubin}
Let $f\in S_2(\GammaD)$ be a newform. As $c$ goes to infinity, the distribution of the sets 
$$\left\{\frac{\langle a/c\rangle}{\sqrt{\log c}} : a\in (\ZZ/c\ZZ)^\times\right\}$$
converges to a normal distribution with mean zero and variance\footnote{In contrast to \cite{MazRub} we define $C_f$ to be negative. The minus sign arises because with our definition the modular symbols are purely imaginary, whereas in \cite{MazRub} they are real.}
\begin{equation}\label{eq constant C_f as in conjecture}
C_f:=-\frac{6}{\pi^2}\prod_{p|D}(1+p^{-1})^{-1}L(\sym^2f,1).\end{equation}
\end{con}

Petridis and Risager proved this conjecture on average over $c\leq X$ as $X\rightarrow\infty$, first in \cite{PetRis04}. We refine their result and show that it remains true when restricting the denominator to squarefree integers. 

\begin{thm}\label{thm main normal distribution on squarefree denominators}
    As $X$ goes to infinity, the values 
$$\left\{\frac{\langle a/c\rangle }{\sqrt{\log c}}: a\in (\ZZ/c\ZZ)^\times, c\leq X, c\text{ squarefree} \right\}$$
approach a normal distribution with mean zero and variance $C_f$.
\end{thm}

To restrict the denominator to thinner sets, sieve methods are the standard tool. Their key input is information on arithmetic progressions. This leads to studying the distribution of modular symbols whose denominators satisfy $c\equiv 0\mods N$ for varying $N=qD$. 
In order to apply the method of moments as in \cite{PetRis} again for such restricted averages, it is essential to make the dependency on $q$ explicit in all moments. This is the main achievement of this work: we succeed in determining the dependency on $q$ and calculating the first two coefficients of the polynomial $P_n$ below for all even moments. More precisely, a simplified version of our main technical result is the following.

\begin{thm}\label{thm main 1 introdution mod symb}
Let $D$ be squarefree, $f\in S_2(\GammaD)$ be a fixed newform and $N=qD$. There exists $\delta>0$ depending on the spectral gap such that
$$\sum_{\substack{c\leq X \\c\equiv 0 \mods N}}\sumst_{a\mods c} \langle a/c \rangle^n=\frac{1}{q\prod_{\substack{p|q\\p\nmid D}}(1+\frac1p)}  P_{n}(\log(X))X^2 +O_{f,n}\left(X^{2-\delta}\log(X)^n\right),$$
where $P_{n}(x)$ is a polynomial of degree $\frac{n}{2}$ for $n$ even and vanishes identically for $n$ odd. Its coefficients depend on $f$. 
The implied constant in the error term is independent of $N$.
\end{thm}

A more general version with congruence condition $(c,N)=u$ can be found in Theorem \ref{thm main general cusp}. This generality is needed to cover all squarefree $c$ without additional restrictions. There we also give an explicit formula for the leading coefficient. An explicit expression for the second coefficient can be deduced from Theorem \ref{thm pole order of M_ab^n} and explicit expressions for all three coefficients of the fourth moment in the case $u=N$ can be obtained using Theorem \ref{thm singular part fourth mom}. To illustrate the shape of these coefficients, we set $\tilde f(z)=\Im(z)f(z)$. The second coefficient of $P_4$ in Theorem \ref{thm main 1 introdution mod symb} is given by 
\begin{align}\label{eq example coefficient}
32 \pi^3 4! \Bigg( \frac{\|f\|_D^{4}\left(-4+\log 4\right)}{\vol(\GammaD\bs\HH)^{3}}
+\frac{2\|f\|_D^{2}\langle \tilde f\bar{\tilde f}c_D'(z),1\rangle_D +\langle R_0^{\reg}\tilde f\bar{\tilde f},\tilde f\bar{\tilde f}\rangle_D}{\vol(\GammaD\bs\HH)^2}\Bigg),
\end{align}
 where $c_D'(z)$ is the second coefficient in the singular expansion of the standard Eisenstein series $E_{\infty,0;D}(z,s)$ at $s=1$ and $R_0^{\reg}$ is the regular part of the resolvent defined in \eqref{eq defi resolvent without constant projection}. 

\begin{rem}
\begin{itemize}
\item The dependency of $P_n$ on $f$, and in particular on its level $D$, is far more involved, as \eqref{eq example coefficient} already shows. Its coefficients involve the Laurent coefficients at $s=1$ of the standard Eisenstein series of level $D$. Apart from the first two, which are given by Kronecker's limit formula, currently no explicit expression for higher coefficients is known.
\item To obtain general arithmetic progressions, a possible strategy could be to introduce character twists in the spirit of work by Blomer and Mili{\'{c}}evi{\'{c}}, \cite{BlomerMilicevic2015}.
\item Our results in arithmetic progressions give access to almost primes, i.e. integers with a bounded number of prime factors, via the fundamental lemma of sieve theory. For primes however the parity problem prevents sieve methods alone from succeeding, and new ideas are needed to control bilinear (type II) sums. In this direction, Kim and Sun \cite{kimsun} computed the first moment averaged over prime denominators $c$, using different methods.
\end{itemize}
\end{rem}

The study of the distribution of modular symbols was initiated by Goldfeld in \cite{Goldfeld2} and \cite{Goldfeld1}. Over the years, two approaches to establish normal distribution have been developed, one using perturbation theory inspired tools and one using dynamics. Petridis and Risager in \cite{PetRis04} proved their results using perturbation theory, a strategy also used by Constantinescu in \cite{Const}, considering modular symbols in $\HH^3$. Nordentoft in \cite{Nor} uses the same perturbation inspired ideas considering additive twists of modular forms, a higher weight analogue of modular symbols.

Furthermore there are results by Lee and Sun \cite{Leesun}, showing the normal distribution for the case of congruence subgroups but using dynamics instead. Using the dynamical approach as well, Bettin and Drappeau \cite{BetDrap} obtain the normal distribution for holomorphic modular forms of arbitrary weight for $SL_2(\ZZ)$. 

Finally, the second moment can also be deduced from work of Blomer, Fouvry, Kowalski, Michel, Mili\'cevi\'c and Sawin in \cite{Blomeretal}. 

We follow the strategy presented in \cite{PetRis} and subsequent work of Nordentoft, \cite{Nor}. To compute the $n$-th moment, we study the analytic properties of the associated generating series 
$$ M^{(n)}(s)=\sum\limits_{\substack{ c\equiv 0\mods N}}\sumst_{a\mods c}\frac{\langle a/c\rangle^n}{c^{2s}}.$$
This is essentially the constant Fourier coefficient of the twisted Eisenstein series given by 
 $$E^{(n)}(z,s)=\sum_{\gamma\in\Gamma_\infty\bs\Gamma_0(N)} \langle a/c\rangle ^n\Im(\gamma z)^s ,$$
which in turn can be decomposed into certain Poincar\'e series for $a+b=n$ given by
$$G^{(a,b)}_{N}(z,s)\coloneqq\sum_{\gamma\in \Gamma_\infty\backslash\Gamma_0(N)}\left(\frac{A(\gamma z)}{-2i}\right)^a\left(\frac{\overline{A(\gamma z)}}{2i}\right)^b  \Im(\gamma z )^{s},$$
involving $A(z)$, the antiderivative of $f$. 
To obtain the analytic properties of $M^{(n)}(s)$ we hence study the analytic behaviour of $G^{(a,b)}_{N}(z,s)$. This is achieved using a recursive relation involving the resolvent of the Laplacian to reduce to the case of standard Eisenstein series.

We need to keep track of $q$ in the whole construction above, most crucially in $G^{(a,b)}_{N}(z,s)$. 
When applying Mellin inversion, the main term arises as the residue of $M^{(n)}(s)\frac{X^{2s}}s$ at $s=1$. Since $M^{(n)}(s)$ has a pole of order $\frac n2+1$ there, this residue involves the full singular part of its Laurent expansion.

To achieve this more precise control, the spectral decomposition of the resolvent plays a central role. For $G^{(0,0)}_{N}(z,s)$, which coincides with the standard Eisenstein series, only the first two coefficients in the Laurent expansion at $s=1$ are known by Kronecker's limit formula.
We therefore make heavy use of the fact that we only need the constant Fourier coefficient of $E^{(n)}(z,s)$: by a formula of \cite{PetRis}, this reduces the problem to controlling certain inner products.

For these inner products the key observation is that we are working with an oldform $f$, because the inner product of a modular form against an Eisenstein series at infinity only sees the level of the modular form. Thus the dependency on $q$ remains controllable.

The outline of this work is as follows. 
\begin{itemize}
\item We start by introducing the necessary properties of Atkin-Lehner operators and Eisenstein series in inner products in Section \ref{s E series and Atkin Lehner thy}. In Section \ref{s resovenvt and laplace op} we introduce the raising and lowering operators, the Laplace operator and its resolvent and develop some crucially needed properties. 
\item We proceed by introducing the setup outlined above in more detail in Section \ref{s setup}. In particular we make the relations between the various objects considered explicit.
\item In Section \ref{s Gab} we refine the study of $G^{(a,b)}_{N}(z,s)$ started in \cite{Nor}, computing the pole order and leading coefficients in the singular expansion at $s=1$. 
\item As a consequence of this, in Section \ref{s: M^n} we establish the poles and leading coefficients for the Dirichlet series $M^{(n)}(s)$.
\item In Section \ref{s small moments} we conclude the proof of the technical version of Theorem \ref{thm main 1 introdution mod symb} and deduce the normal distribution on squarefree denominators.  
\end{itemize}

 \subsection*{Acknowledgements}
 This work was supported by SNSF, grant 200021-197045. 
 The author would like to thank Filippo Berta, Manuel Lüthi, Petru Constantinescu, Asbj\o rn Nordentoft and especially Philippe Michel for countless stimulating discussions, generously sharing ideas, feedback and helpful references. 
 The author would like to thank Yiannis Petridis for his feedback and for pointing out \cite{GoldfeldABC}, Anke Pohl for elaborate explanations on how one could proceed with the dynamical approach and Dinakar Ramakrishnan for the crucial remark to restrict this work to real modular symbols.

\subsection*{Use of AI}
The possibility of generalizing the results from the fourth moment to all moments was pointed out by Claude Opus 5.5 (Anthropic). More precisely, Claude pointed out that Corollary \ref{cor inner product ff e at general cusp with atkin lehner thy} may be generalized to Proposition \ref{prop E series against phi at ALcusp} and drafted Proposition \ref{prop sing part D^n independent of q} and the idea behind its proof, which the author then checked and wrote out in full. The paper as a whole was written by the author. Beyond this, AI was used only to improve the language, correct typos and point out imprecisions.

\subsection*{Notation}

Throughout the paper we fix a squarefree integer $D$ and a newform $f\in S_2(\GammaD)$, normalized so that the first Fourier coefficient equals $1$. We consider $N=qD$ for varying $q$ and $f\in S_2(\GammaN)$ as an oldform.

If $\gamma$ and $a,b,c$ or $d$ appear in the same equation, $a,b,c$ and $d$ are the respective entries of $\gamma=\begin{psmallmatrix}
    a&b\\c&d
\end{psmallmatrix}$.

An automorphic form $\varphi$ of weight $k$ for the group $\Gamma_0(N)$ satisfies for all $\gamma \in \Gamma_0(N)$
\begin{equation}\label{eq automorphic forms under group action}
    \varphi|_\gamma (z) :=j_\gamma (z)^{-k}\varphi (\gamma z)=\varphi(z).
\end{equation}
For a modular form $f\in S_2(\GammaN)$, we denote $\tilde f(z)=yf(z)$, where $y=\Im(z)$. Then $\tilde f(z)$ satisfies \eqref{eq automorphic forms under group action}.

We denote 
$$\volN :=\vol(\Gamma_0(N)\backslash \HH)=\frac \pi 3 N\prod_{p|N}\left(1+\frac{1}{p}\right).$$
We define the inner product as
$$\langle f,g \rangle_N =\int_{\Gamma_0(N)\bs \HH}f(z)\overline{g(z)}\, \dd\mu(z).$$
We may omit the subscript if the inner product is for the group $\Gamma_0(N)$ for $N=qD$.
For $f,g\in S_2(\Gamma_0(D))$ and $\gamma\in GL_2^+(\QQ)$ we have (\cite{Iw.TopicsAutoForms}, Prop. 6.19)
\begin{equation}\label{eq modular action is adjoint}
\langle (yf|_\gamma(z)), yg(z)\rangle_N=\langle yf(z), (yg|_{\gamma^{-1}}(z))\rangle_N.\end{equation}
If furthermore $N=qD$ we have
$$\langle \tilde f, \tilde g\rangle_{N}=[\Gamma_0(D):\Gamma_0(N)]\langle  \tilde f, \tilde g\rangle_{D}=q\prod_{\substack{p|q\\p\nmid D }}\left(1+\tfrac 1p\right)\langle \tilde f, \tilde g\rangle_{D}.$$
We denote $\tilde q := q\prod_{\substack{p\mid q\\p\nmid D}}(1+\tfrac{1}{p})$. For $f(z)$ in an orthonormal basis of $\Gamma_0(N)$ we assume $\|f\|^2_N:=\langle \tilde f,\tilde f \rangle_N=1$. In particular the constant function in the orthonormal basis for the group $\Gamma_0(N)$ is given by $\frac{1}{\volN^{1/2}}$.

We write $\sumst_{a\mods c}$ for the sum over integers $a$ between $1$ and $c$ that are coprime to $c$.
The symbol $\varepsilon$ denotes an arbitrarily small positive constant, not necessarily the same at each occurrence.
As usual we denote $e^{2\pi i x}$ by $e(x)$.

\section{Eisenstein series and Atkin-Lehner theory} \label{s E series and Atkin Lehner thy}
In this section we introduce Eisenstein series and selected results from Atkin-Lehner theory. The goal in mind is to relate the inner product of an oldform of level $D|N$ against an Eisenstein series at an Atkin-Lehner cusp for $\Gamma_0(N)$ to its inner product against the Eisenstein series at the cusp $\infty$ for $\Gamma_0(D)$.

\subsection*{Scaling matrices and Atkin-Lehner theory}

\begin{prop}
 A set of inequivalent cusps $\mathfrak{a}=\frac{a}{u}$ for $\Gamma_0(N)$ is given by 
$$\frac{a}{u}\text{ with }a,u>0, \ u|N,\ (a,u)=1, \ a\mods {(u,N/u)}.$$  Two cusps $\frac{a_1}{u_1}$ and $\frac{a_2}{u_2}$ are equivalent if and only if $u_1=u_2$ and $a_1\equiv a_2\mods{(u_1,N/u_1)}.$ 
\end{prop}

\begin{proof}
 \cite{kiralyoung}, Prop. 3.1. 
\end{proof}

We call a cusp $\tfrac1u$ an Atkin-Lehner cusp, if $(u,N/u)=1$. The Atkin-Lehner cusps are therefore parametrized by $\frac 1u$ with $u|N$ and $(u,\tfrac Nu)=1$.
If furthermore $N=qD$, $v \mid D$, $w\mid q$ and $(vw,D)=v$, then for $\Gamma_0(D)$ the cusp $\frac 1u=\frac{1}{vw}$ is equivalent to $\frac{1}{v}.$

For the following, assume $(u,\tfrac Nu)=1$ and denote $n=\frac Nu$.
A scaling matrix for the cusp $\frac{1}{u}$ is a matrix $\sigma_{\frac 1u}$ such that $\sigma_{\frac{1}{u}}\infty=\frac1u$ and $\sigma_{\frac 1u}^{-1}\Gamma_{\frac 1u}\sigma_{\frac 1u}=\Gamma_\infty$.
Following \cite{kiralyoung}, Sec. 2.2 we choose the scaling matrices such that they are an acceptable choice for the Atkin-Lehner operator $W_n$ at the same time.
\begin{equation}\label{eq choice atkin lehner and scaling matrix}
W_n=\sigma_{\frac 1u}=\begin{pmatrix}
    1 &\frac{n\bar n-1}{u}\\u& n\bar n
\end{pmatrix}\begin{pmatrix}
    \sqrt{n}&0 \\0&1/\sqrt{n}
\end{pmatrix},\end{equation}
where $\bar n$ is such that $n\bar n \equiv 1\mods u$. 
This matrix normalizes $\Gamma_0(N)$, i.e. $$\sigma_{\frac 1u}^{-1}\Gamma_0(N)\sigma_{\frac1u}=\Gamma_0(N)=\sigma_{\frac 1u}\Gamma_0(N)\sigma_{\frac1u}^{-1}.$$ 
Therefore, if $F$ is a fundamental domain for $\Gamma_0(N)\bs \HH$, so is $\sigma_{\frac1{u}}F$.

\begin{lem}\label{lem phi under ALop that does not divide level}
   Let $N=qD$. Consider $r|q$ such that $(r,\tfrac {N}r)=1$. For $\phi$ automorphic of level $D$ and weight $0$ we have 
   $$\phi|_{W_r}(z)=\phi(rz).$$
\end{lem}
\begin{proof}
Since $D\mid \frac{N}{r}$, for the first factor in the definition of $W_r$ we have
$$\begin{pmatrix}
    1 &\frac{r\bar r-1}{N/r}\\\frac Nr& r\bar r
\end{pmatrix}\in \Gamma_0(D).$$
It is an easy computation that for 
$$\gamma=\begin{pmatrix}
    \sqrt{r}&0 \\0&1/\sqrt{r}
\end{pmatrix}$$
and $\phi$ of weight $0$
we have $\phi |_{\gamma}=\phi (rz)$. This shows the claim. 
\end{proof}

Next we consider the action of Atkin-Lehner operators on oldforms.
As before we write $u=vw$ with $v|D$, $w|q$ and define $t$ and $r$ to be such that $tv=D$ and $rw=q$. 
\begin{lem}\label{lem atkin lehner operator acting on oldorms}
Let $f\in S_2(\Gamma_0(D))$ be a newform of level $D$ and let $N=qD$. We consider $f(z)$ as an oldform in $S_2(\Gamma_0(N))$. 
For $t| D$ with $(t,\tfrac Nt)=1$ and $r|q$ with $(r,\tfrac Nr)=1$, let $W_t$ and $W_r$ be the Atkin-Lehner operators for the group $\Gamma_0(N)$. 
We have 
$$f|_{W_t}(z)=\eta_t(f) f(z),$$
where $\eta_t(f)=\pm 1$ is the Atkin-Lehner eigenvalue for the group $\Gamma_0(D)$. 
For the action of $W_r$ we obtain
$$f|_{W_r}(z)=rf(rz).$$ 
In particular
\begin{equation}\label{eq f^2 under atkin lehner op}
    |f\vert_{W_{tr}}(z)|^2=r^2|f(rz)|^2.
\end{equation}
\end{lem}

\begin{proof}
For $m_1,m_2|N$ with $(m_1,m_2)=1$ we have $W_{m_1m_2}=W_{m_1}\circ W_{m_2}$ as operators\footnote{Note that this is not an equality for the above matrices.} (in general $W_{m}\circ W_{n}=W_{\frac{mn}{(m,n)^2}}$).
We can hence consider the action of $W_t$ and $W_r$ separately and combine the results in the end.
Since $(t,\tfrac Nt)=1$, for $t|D$ the operator $W_t$ is the same over $\Gamma_0(N)$ and $\Gamma_0(D)$. The first claim follows immediately from this observation and \cite{atkinlehner}, Thm. 3. 
The identity $f|_{W_r}(z)=rf(rz)$ follows analogously to Lemma \ref{lem phi under ALop that does not divide level}. 
\end{proof}

\subsection*{Eisenstein series and a key property}

We denote 
\begin{equation}\label{eq defi standard E series}
E_{\mathfrak{a},k;N}(z,s)=\sum_{\gamma\in \Gamma_\mathfrak{a}\bs\Gamma}j_{\sigma_\mathfrak{a}^{-1}\gamma}(z)^{-k}\Im(\sigma_\mathfrak{a}^{-1}\gamma z)^s, \ \Re(s)>1.\end{equation}
To ease notation, if the cusp is equivalent to infinity, if the weight equals zero or if the level of the group is clear, we may suppress either from the notation. To avoid confusion between the cusp and weight, we will always write the cusp as $\mathfrak{a}, \mathfrak{b}$, a fraction or $\infty$ if it is the cusp at $i\infty$ corresponding to $\frac{1}{N}$.

\begin{lem}\label{lem E series cusp change}
If $\tau\in SL_2(\RR)$ normalizes $\Gamma_0(N)$, we have
    $$E_{\mathfrak{a},0;N}(\tau z,s)=E_{\tau^{-1}\mathfrak{a},0;N}(z,s).$$
\end{lem}
\begin{proof}
   See \cite{GoldsteinI}, Lem. 5.1.
\end{proof}
In particular for $\mathfrak{a}=\infty$, an Atkin-Lehner cusp $\mathfrak{b}$ and $\tau=\sigma_\mathfrak{b}^{-1}$ we obtain 
$$E_{\mathfrak{b},0;N}(z,s)=E_{\infty,0;N} (\sigma_\mathfrak{b}^{-1} z,s).$$
Similarly one can show that 
\begin{equation}\label{eq eisensteinseries cusp change for higher weight}
    j_{\sigma_\mathfrak{a}}(z)^{-k}E_{\mathfrak{a},k;N}(\sigma_az,s)=E_{\infty,k;N}(z,s).
\end{equation}

\begin{prop}\label{prop laurent expansion standard eisenstein series level N}
At $s=1$ the Eisenstein series $E_{\mathfrak{a},0;N}$ has a pole of order $1$ with singular expansion 
$$E_{\mathfrak{a},0;N}(z,s)=\frac{1}{\volN}(s-1)^{-1}+c_{\mathfrak{a};N}'(z)+c''_{\mathfrak{a};N}(z)(s-1)+O((s-1)^2).$$
We denote $c'_N(z)=c'_{\infty;N}(z)$ and  $c''_N(z)=c''_{\infty;N}(z)$
\end{prop}
\begin{proof}
    \cite{Iw.spectralAutoForms}, Prop. 6.13. 
\end{proof}

Note that the coefficients in the singular expansion are real.
The coefficient $c_1'(z)$ is given by Kronecker's limit formula. Its expression involves the Dedekind $\eta$-function. Goldstein generalized this to general Fuchsian groups. An explicit expression for $c_{\mathfrak{a};N}'(z)$ for the group $\Gamma(N)$ (not $\Gamma_0(N)$) can be found in \cite{GoldsteinI}, Thm. 5.3. 
The dependency on $N$ in this case is very involved. Hence singling out the dependency on $q$ straight from this formula seems not possible. 

In inner products with an automorphic form on the other hand, the level dependency can be reduced to be the level of the automorphic form. For the cusp at infinity this is particularly nice.

\begin{prop}\label{prop E series inner product level change}
   Let $N=qD$ and let $\phi$ be an automorphic form of weight $k$ for $\Gamma_0(D)$, rapidly decaying at $\infty$.
    Then 
    $$\langle \phi(z), E_{\infty,k;N}(z,\bar s)\rangle_{N} =\langle \phi(z),E_{\infty,k;D}(z,\bar s)\rangle_D. $$
\end{prop}
\begin{proof}
Since $\phi$ is automorphic for $\Gamma_0(D)$, we have for all $\gamma\in \Gamma_0(N)\subset \Gamma_0(D)$ that $\phi(z)=j_\gamma(z)^{-k}\phi(\gamma z)$. Let $F_{N}$ be a fundamental domain for $\Gamma_0(N)\bs\HH$. We have 
    \begin{align*}
        \langle \phi(z), E_{\infty,k;N}(z,\bar s)\rangle_{N}
        &=\int_{\Gamma_0(N)\bs\HH}\sum_{\gamma\in \Gamma_\infty\bs \Gamma_0(N)}\phi(\gamma z)j_\gamma(z)^{-k}\Im(\gamma z)^{s}\overline{j_\gamma(z)^{-k}} \, \dd\mu(z) \\
       &=\sum_{\gamma\in \Gamma_\infty\bs \Gamma_0(N)}\int_{\gamma F_{N}}\phi(z)\Im(z)^{s}\, \dd\mu(z) \\
    &=\int_0^\infty\int_0^1\phi(z)\Im(z)^{s}\ \frac{\dd x\dd y}{y^2}, \\
      \end{align*}
where in the last step we have used that we can patch together the fundamental domains $\gamma F_{N}$ for $\gamma\in \Gamma_\infty\bs\Gamma_0(N)$ to be a fundamental domain for $\Gamma_\infty\bs\HH$. This we chose to be $[0,1]\times [0,\infty]$. 

Analogously we have $\langle \phi(z),E_{\infty,k;D}(z,\bar s)\rangle_D=\int_0^\infty\int_0^1\phi(z)\Im(z)^{s}\ \frac{\dd x\dd y}{y^2}$ which finishes the proof. 
\end{proof}
At a general Atkin-Lehner cusp the relation of inner products takes the following shape. 
\begin{prop}\label{prop E series against phi at ALcusp}
   Let $D$ be squarefree, $N=qD$, $v\mid D$ and $w\mid q$ be such that $(vw,\tfrac {N}{vw})=1$ and $(\tfrac qw,D)=1$. Let $\phi$ be an automorphic form of weight $0$ for $\Gamma_0(D)$, of moderate growth at all cusps and rapidly decaying at the cusp $\tfrac 1v$.
    Then 
    $$\langle \phi(z), E_{\frac{1}{vw},0;N}(z,\bar s)\rangle_{N} =\left(\frac{q}{w}\right)^{1-s}\langle \phi(z),E_{\frac 1v,0;D}(z,\bar s)\rangle_D.$$
\end{prop}

\begin{proof}
   Set $r=\frac qw$ and $t=\frac Dv$. Since $\tfrac{1}{vw} $ is an Atkin-Lehner cusp, it is the image of $\infty$ under an Atkin-Lehner operator. We may therefore use Lemma \ref{lem E series cusp change} and an analogue of \eqref{eq modular action is adjoint} for Eisenstein series and obtain  
\begin{align*}
    \langle \phi(z), E_{\frac 1{vw},0;N}(z,\bar s)\rangle_N&=\langle \phi(z), E_{\frac 1{N},0;N}(\sigma_{\frac1{vw}}^{-1}z,\bar s)\rangle_N \\
    &=\langle \phi |_{\sigma_{\frac{1}{vw}}} (z), E_{\frac 1{N},0;N}(z,\bar s)\rangle_N. 
\end{align*}
Here we used that $\sigma_{\frac{1}{vw}}^{-1} F$ is again a fundamental domain for $\Gamma_0(N)\bs \HH$, as $\sigma_{\frac{1}{vw}}$ normalizes $\Gamma_0(N)$. 
Now $\sigma_{\frac{1}{vw}}=W_{rt}$, and since $(r,t)=1$, we have $W_{rt}=W_t\circ W_r$ as operators (though not as matrices). The operator $W_t$ for $\Gamma_0(N)$ is also an Atkin-Lehner operator for $\Gamma_0(D)$. Hence $\psi:=\phi|_{W_t}$ is again an automorphic form of weight $0$ for $\Gamma_0(D)$. Therefore, using Lemma \ref{lem phi under ALop that does not divide level}, we obtain $$\phi|_{W_{rt}}(z)=(\phi|_{W_t})|_{W_r}(z)=\psi(rz).$$ 
Since $W_t$ maps $\infty$ to a cusp equivalent to $\tfrac1v$, the form $\psi$ decays rapidly at $\infty$.
Consequently, \begin{align*}
   \langle \phi |_{\sigma_{\frac{1}{vw}}} (z), E_{\frac 1{N},0;N}(z,\bar s)\rangle_N=\langle \psi(rz), E_{\frac 1{N},0;N}(z,\bar s)\rangle_N.
\end{align*}
We denote the constant Fourier coefficient of $\psi$ by 
$$a_{0,\psi}(y)=\int_0^1\psi(x+iy)\dd x.$$
As $\psi(rz)$ is $\GammaN$-invariant, the usual unfolding argument gives
\begin{align*}
\langle \psi(rz), E_{\frac 1{N},0;N}(z,\bar s)\rangle_N
     &= \int_{\Gamma_0(N)\bs \HH} \psi(rz) \sum_{\gamma\in \Gamma_{\infty}\bs \Gamma_0(N)}\Im(\gamma z)^{s}\ \frac{\dd x\dd y}{y^2} \\
     &=\sum_{\gamma\in \Gamma_{\infty}\bs \Gamma_0(N)}\int_{\gamma F}  \psi(r\gamma^{-1}z) \Im( z)^{s}\ \frac{\dd x\dd y}{y^2} \\
    &= \int_0^{\infty}\int_0^1 \psi(rz) y^{s}\ \frac{\dd x\dd y}{y^2} \\
    &=\int_0^{\infty} a_{0,\psi}(ry) y^{s-2} \dd y \\
&=r^{1-s}\int_0^{\infty} a_{0,\psi}(y) y^{s-2} \dd y \\
 &=r^{1-s} \langle \psi(z), E_{\frac 1{D},0;D}(z,\bar s)\rangle_D.
\end{align*}
By the same argument as above at level $D$, we obtain
\begin{align*}
r^{1-s}\langle \psi(z), E_{\frac 1{D},0;D}(z,\bar s)\rangle_D
&=r^{1-s}\langle \phi|_{W_t}(z), E_{\frac 1{D},0;D}(z,\bar s)\rangle_D \\
&=r^{1-s}\langle \phi(z), E_{\frac 1{v},0;D}(z,\bar s)\rangle_D.
\end{align*}
Recalling that $r=\tfrac qw$ finishes the proof. 
\end{proof}
We finish this section by specializing Proposition \ref{prop E series against phi at ALcusp} to $\tilde f\bar{\tilde f}$ and deducing the explicit dependency on $q$ in the constant coefficient of 
$$   \langle \tilde f(z)\overline{\tilde f(z)}, E_{\frac 1{vw},0;N}(z,\bar s)\rangle_N.$$
\begin{cor}\label{cor inner product ff e at general cusp with atkin lehner thy} Let $D$ be squarefree, $N=qD$ and let $f\in S_2(\Gamma_0(D))$ be a newform. 
Let $v\mid D$ and $w\mid q$ be such that $(vw,\tfrac N{vw})=1$, i.e. $\frac{1}{vw}$ is an Atkin-Lehner cusp, and $(\tfrac qw,D)=1$.
\begin{enumerate}[(i)]
    \item We have  
    \begin{equation*}
    \langle \tilde f(z)\overline{\tilde f(z)}, E_{\frac 1{vw},0;N}(z,\bar s)\rangle_N=\left(\frac{q}{w}\right)^{1-s}  \langle \tilde f(z)\overline{\tilde f(z)}, E_{\infty,0;D}(z,\bar s)\rangle_D.
\end{equation*}
\item At $s=1$ we have the singular expansion 
   \begin{align*}       
    \langle \tilde f(z)&\overline{\tilde f(z)}, E_{\frac 1{vw},0;N}(z,\bar s)\rangle_N \\
    &= \frac{\|f\|^2_D}{\volD}(s-1)^{-1}+\langle \tilde f(z) \overline{\tilde f(z)},c'_{D}(z)\rangle_D-\frac{\log \left(\frac qw\right)\|f\|^2_D}{\volD}+O(s-1).\end{align*} 
\end{enumerate}
    
\end{cor}

\begin{proof}
The identity of inner products is a consequence of Proposition \ref{prop E series against phi at ALcusp} applied to $\phi=\tilde f \overline{\tilde f}$.
Note that for $t\mid D$ we have
    $f|_{W_t}(z)=\eta_t(f) f(z)$ and therefore $\tilde f|_{W_t}(z)\overline{\tilde f|_{W_t}(z)}= \tilde f(z) \overline{\tilde f(z)}$. Therefore we do not need the last step to change from the cusp $\tfrac1D$ (which corresponds to the cusp at $\infty$) to the cusp $\tfrac1v$.
    
    To deduce the singular expansion, we note that by Proposition \ref{prop laurent expansion standard eisenstein series level N} we have
$$\langle \tilde f(z)\overline{\tilde f(z)}, E_{1/D,0;D}(z,\bar s)\rangle_D=\frac{\|f\|^2_D}{\volD}(s-1)^{-1}+\langle \tilde f(z) \overline{\tilde f(z)},c'_{D}(z)\rangle_D+O(s-1).$$
The claim follows using the Taylor expansion 
$$\left(\frac qw\right)^{1-s}=1+\sum_{j=1}^\infty\frac{(-\log(q/w))^j}{j!}(s-1)^j.\qedhere$$
\end{proof}

\section{Resolvent of the Laplace operator} \label{s resovenvt and laplace op}
In this section we introduce raising and lowering operators and the resolvent of the Laplacian. We show some of their properties that are important in later sections.
\begin{rem}
Note that the signs in the definitions of the raising and lowering operators, Laplacian and resolvent vary in the literature. We match the definitions in \cite{Nor}, leading to the constant projection of the resolvent being defined positive. In \cite{PetRis} the lowering operator, Laplacian and resolvent are defined with opposite signs. If needed, we mention the convention in the references used so that no confusion arises. 
\end{rem}

\subsection*{Raising and lowering operators}

We define the raising and lowering operators acting on smooth functions in $L^2(\Gamma, k)$ by 
$$ K_k:C^{\infty}(\HH)\cap L^2(\Gamma,k)\rightarrow C^{\infty}(\HH)\cap L^2(\Gamma,k+2), \qquad K_k:=(z-\bar z)\frac{\partial}{\partial z}+\frac k2, $$
$$ L_k:C^{\infty}(\HH)\cap L^2(\Gamma,k)\rightarrow C^{\infty}(\HH)\cap L^2(\Gamma,k-2), \qquad L_k:=(z-\bar z)\frac{\partial}{\partial \bar z}+\frac k2.$$
We denote the raising operator by $K_k$, because we reserve $R_k$ for the resolvent. 
Note that these operators do not depend on the group $\Gamma$, only on the weight. In particular when applied to a modular form, they are independent of its level. Furthermore we have \begin{equation}\label{eq loweing operator is minus complex conjugate raising operator}    
K_k=-\overline{L_{-k}}\text{ and }L_k=-\overline{K_{-k}}.
\end{equation}

The raising and lowering operators satisfy the product rule. More precisely for $f$ of weight $l$ and $g$ of weight $k-l$ we have
\begin{align}
   K_{k}(fg)&=(K_l f)g+fK_{k-l} g, \label{eq raising operator satisfies product rule} \\
L_{k}(fg)&=(L_l f)g+fL_{k-l} g.\label{eq lowering operator satisfies product rule}
\end{align}
This follows from
    \begin{align*}
        K_k(fg)&=(z-\bar z)\left(\frac{\partial f}{\partial z}g+\frac{\partial g}{\partial z}f\right)+\frac{(k-l)}{2}fg+\frac{l}{2}fg\\
        &=gK_l f+fK_{k-l} g
    \end{align*}
and a similar relation for the lowering operator. 
This is particularly interesting for $f\in S_2(\Gamma)$ a holomorphic modular form, since in this case we have (\cite{DFI}, p. 507)
\begin{equation}\label{eq raising lowering operator vanish for yf}
L_2(yf(z))=0\text{ and }K_{-2}(y\overline{f(z)})=0.\end{equation}

The action on Eisenstein series also admits an explicit description. For weight $k$, we have (\cite{DFI}, (4.47) and (4.48))
\begin{align} 
K_kE_{\mathfrak{a},k}(z,s)&=\left(\frac k2+s\right)E_{\mathfrak{a},k+2}(z,s),\label{eq Esienstein with raising op}
\\ L_kE_{\mathfrak{a},k}(z,s)&=\left(\frac k2-s\right)E_{\mathfrak{a},k-2}(z,s)\label{eq Esienstein with lowering op}.\end{align}
Lastly, the raising and lowering operators are each other's adjoint. More precisely, for $f$ smooth of weight $k$ and $g$ smooth of weight $k+2$ we have that
\begin{equation}\label{eq raising lowering op self adjoint}
\langle K_kf,g\rangle =\langle f,L_{k+2}g \rangle\text{ and }\langle L_{k+2}g,f\rangle =\langle g,K_{k}f \rangle,
\end{equation}
see \cite{Bump}, Prop. 2.1.3 (note that he defines the lowering operator with a minus).

This implies the self-adjointness of $L^{(1)}$, another operator that will play an important role. 
Motivated by perturbation theory Petridis and Risager define in \cite{PetRis}, Sec. 4 the operators $L^{(1)}$ and $L^{(2)}$ given by\footnote{Note that our lowering operator $L_0$ corresponds to $-L_0$ in \cite{PetRis}.}
\begin{align}
    L^{(1)}h&=-2\pi y \left(\overline{f(z)}K_0h+f(z)L_0h\right), \label{eq defi L^1} \\
    L^{(2)}h&=-8\pi^2 yf(z)\overline{yf(z)}h \label{eq defi L^2}.
\end{align}
The operators $L^{(1)}$ and $L^{(2)}$ are self-adjoint.
This follows from \eqref{eq raising operator satisfies product rule}, \eqref{eq lowering operator satisfies product rule}, \eqref{eq raising lowering operator vanish for yf} and \eqref{eq raising lowering op self adjoint}.

\subsection*{The Laplacian}

We define the Laplace operator of weight $k$ by 
\begin{align*}
\Delta_k&=-y^2\left(\frac{\partial ^2}{\partial x^2}+\frac{\partial^2}{\partial y^2}\right)+iky\frac{\partial}{\partial x}\\&=(z-\bar z)^2\frac{\partial}{\partial z}\frac{\partial}{\partial \bar z}+\frac{k}{2}(z-\bar z)\left(\frac{\partial}{\partial z}+\frac{\partial}{\partial \bar z}\right).\end{align*}
It relates to the raising and lowering operator by $$\Delta_k=K_{k-2}L_k+\lambda(k/2)=L_{k+2}K_k+\lambda(-k/2),$$
where $\lambda(s)=s(1-s)$. 
It follows that 
    $$K_k\Delta_k=\Delta_{k+2}K_k\text{ and }L_k\Delta_k=\Delta_{k-2}L_k.$$
Using the adjointness of $L_k$ and $K_k$ we have
for smooth functions $f$ and $g$ that
$$\langle \Delta_k f,g\rangle =\langle f,\Delta_kg\rangle.$$
The Laplace operator has a self-adjoint extension to $L^2(\Gamma,k)$ by a theorem of Friedrichs (see for example \cite{Iw.spectralAutoForms}, Thm. A.3). Abusing notation we denote this extension by $\Delta_k$ as well. By a theorem of von Neumann, the space $L^2(\Gamma,k)$ has a complete spectral resolution.

An eigenfunction of the Laplacian with eigenvalue $\lambda$ is a function $u_i$ satisfying \begin{equation}\label{eq eigenvalue equation for laplacian}
(\Delta_k-\lambda)u_i=0.\end{equation} We write the eigenvalue in the form $\lambda(s):=s(1-s)$ and denote the set of all $\lambda(s)$ -- the spectrum of $\Delta_k$ -- by $\spec(\Delta_k)$. 

\begin{thm}[Spectral theorem]\label{thm spectral resolution of Delta}
    Every function $f\in L^2(\GammaN, k)$ decomposes as
    \begin{align*}        
    f(z)=&\delta_{k=0}\langle f,1\rangle_N \frac{1}{\volN}+\sum_{j}\langle f,u_j\rangle_N u_j(z) \\&\qquad +\sum_{\substack{\mathfrak{a}\text{ cusp}\\ \text{ for }\Gamma_0(N)}}\frac{1}{4\pi}\int_{\RR}\langle f(w), E_{\mathfrak{a},k}(w,\tfrac 12+it)\rangle_N E_{\mathfrak{a},k}(z,\tfrac 12 +it)\, \dd t.\end{align*}
    Here the sum over $j$ is over a complete orthonormal basis of Maass cusp forms of weight $k$ for $\GammaN$, that we assume to be Hecke eigenforms.
    The second sum is the continuous part of the Eisenstein spectrum of weight $k$ for $\Gamma$. For $k=0$ we have the constant function from the residual spectrum of the Eisenstein series. 
\end{thm}
\begin{proof}
    For $k=0$ this is a combination of \cite{Iw.spectralAutoForms}, Thm. 7.3 and Thm. 4.7. 
    For general $k$ see \cite{DFI}, Prop. 4.1 combined with Prop. 4.2.
\end{proof}

One can show\footnote{See for example \cite{DFI}.} that 
$$\spec \Delta_k \subset [1/4,\infty)\cup \{\lambda_0=0,\lambda_1,\ldots,\lambda_m\}\cup\{\lambda(1),\ldots \lambda(k/2)\}.$$
The first set is the continuous spectrum coming from the Eisenstein series having the eigenvalues $\lambda(1/2+it)=1/4+t^2$, the second part is the constant eigenfunction together with exceptional Maass forms and the third part is coming from holomorphic cusp forms: for instance for $f\in S_2(\GammaD)$, the function $\tilde f=yf(z)$ satisfies $\Delta_2\tilde f=\lambda(1) \tilde f=0$.

\begin{rem}
Selberg conjectured, that for congruence subgroups $\Gamma_0(N)$ there are no exceptional Maass forms. Towards his hypothesis, the best result known is the spectral gap of the Laplace operator $\frac{1}{2}+\frac{7}{64}<\Re(s) < 1$ independently of the level $N$, established by Kim and Sarnak \cite{KimSarnak}. 
This suffices for us to isolate the main term. In the following sections we hence focus on the analysis of the pole at $s=1$. 
\end{rem}

\subsection*{The resolvent}
The resolvent was originally introduced to study the spectrum of the Laplacian\footnote{For a more detailed study see Fay \cite{Fay}.}. As we only need its properties for weight 0, we mostly restrict our attention to this case here. Since the next section frequently refers to \cite{Iw.spectralAutoForms}, we note already that our sign convention for the resolvent and Laplacian is opposite to the one used there.

We define Green's function to be a solution to $(\Delta_0-s(1-s))F=0,$ that is linearly independent from the hypergeometric function. It is given by 
$$G_s(u)=\frac{1}{4\pi}\int_0^1(\xi(1-\xi))^{s-1}
(\xi+u)^{-s} \, \dd\xi,$$
see \cite{Iw.spectralAutoForms}, Chap. 1.7 for more details.
We define the resolvent to be the integral operator that has Green's function as kernel function,
$$(R_0(s)f)(z)=\int_{\HH}G_s(u(z,w))f(w)\, \dd\mu (w).$$
Here $u(z,w)$ denotes the point pair invariant $u(z,w)=\frac{|z-w|^2}{4\Im z\Im w}.$
Since $u(z,w)=u(\gamma z,\gamma w)$, for $\Gamma$-invariant functions $f:\Gamma\bs\HH\rightarrow\CC$ 
the resolvent equals
$$R_0(s)f(z)=\frac 12\int_{\Gamma\bs\HH}\sum_{\gamma\in \Gamma}G_s(u(z,\gamma w))f(w)\, \dd\mu(w).$$
We therefore define the resolvent kernel to be 
$$r_0(z,w,s)=\frac 12\sum_{\gamma\in \Gamma}G_s(u(z,\gamma w)),$$
so that
$$R_0(s)f(z)=\int_{\Gamma\bs\HH}r_0(z,w,s)f(w)\, \dd\mu(w).$$

A similar construction for general weight $k$ can be found in the work of Elstrodt, \cite{Elstrod1}, \cite{Elstrod2}, \cite{Elstrod3}.
We write $R_k(s)$ for the resolvent of weight $k$ at $s$. In the following we frequently suppress $s$ from the notation to keep expressions well arranged.

The resolvent $R_k(s)$ is a meromorphic operator for $\Re(s)>1/2$ with poles whenever $\lambda(s)\in \spec \Delta_k$. Away from these points it acts boundedly on $L^2(\Gamma,k)$.
For $\lambda(s)$ away from $\spec \Delta_k$ we have
$$(\Delta_k -(s(1-s)))R_k(s) f=f.$$

It is clear from its definition that for a constant or a function $h$ independent of $z$ we have $$R_k(s)(hf(z))=hR_k(s)(f(z)).$$
Furthermore, the adjoint of the resolvent at $s$ is the resolvent at $\bar s$.
\begin{lem}\label{lem resolvent self adjoint}
Let $f,g\in L^2(\Gamma,k)$. Then 
    $$\langle R_k(s) f,g\rangle =\langle f,R_k(\bar s) g\rangle.$$
\end{lem}
\begin{proof} 
By \cite{Elstrod1}, (5.30) we have $\overline{r_k(z,w,s)}=r_k(w,z,\bar s)$. The claim follows immediately. 
\end{proof}

An important tool for us is the spectral expansion of the resolvent itself. 
To prove Theorem \ref{thm main 1 introdution mod symb}, it suffices to treat the constant projection of the resolvent in a special manner. In a neighbourhood of $s=1$ we have
\begin{equation}\label{eq defi resolvent without constant projection}
    R_0(s) f=\frac{\langle f,1\rangle_\Gamma }{\vol(\Gamma\bs\HH) s(s-1)}+R^{\reg}_0(s)f,
\end{equation}
where $R^{\reg}_0(s)$ is regular at $s=1$.

The spectral expansion of $r_0(z,w,s)-r_0(z,w,a)$ in \cite{Iw.spectralAutoForms}, Thm. 7.5, yields a functional equation for the resolvent kernel relating $s$ and $1-s$. This proved to be very useful to deduce an explicit formula for the constant Fourier coefficient of the twisted Eisenstein series (done in \cite{PetRis}, see Lemma \ref{lem formula for constant fourier coeff petris two cusps}). 
\begin{thm}\label{thm resolvent limiting absorption principle} For $s$ and $1-s$ non-singular we have  
    $$r_0(z,w,s)-r_0(z,w,1-s)=\frac{-1}{1-2s}\sum_{\mathfrak{a}}E_{\mathfrak{a},0}(z,s)E_{\mathfrak{a},0}(w,1-s).$$
\end{thm}
\begin{proof}
    See \cite{Iw.spectralAutoForms}, (7.19). Note that our definitions have opposite signs.
\end{proof}

Lastly we state the bound on the operator norm of the resolvent, needed to bound Eisenstein series in the following section. 
\begin{lem}\label{lem op norm for res}
    For $s$ away from $\spec (\Delta)$ the operator norm of the resolvent is bounded by
    $$\|R_k(s)\|\leq \frac{1}{\dist(\lambda(s), \spec (\Delta_k))}.$$
\end{lem}
\begin{proof}
    See for example \cite{Iw.spectralAutoForms}, Appendix A. A more precise computation of the norm of the resolvent kernel for general weight can be found in \cite{Elstrod2}, Sec. 7.
\end{proof}

\section{Setup and relations}\label{s setup}
In this section we introduce the objects outlined in the introduction in more detail. We stay brief and refer the reader to \cite{PetRis} or \cite{Nor} for a more detailed background. 
Recall that we fix $D$ squarefree, a newform $f\in S_2(\Gamma_0(D))$ and consider $N=qD$ for varying $q$.

\subsection*{Modular symbols for two cusps}
We obtain the arithmetic progressions of the shape $c\equiv 0\mods N$ by using that the double coset
$$ \Gamma_\infty\bs \GammaN/\Gamma_\infty$$
is parametrized by $$T_{\infty\infty}=\left\{\tfrac ac \mods 1: c>0,\ (a,c)=1 \text{ and } c\equiv 0\mods N\right\}.$$
To treat the more general congruence condition $(c,N)=u$, we consider two cusps $\mathfrak{a}$ and $\mathfrak{b}$ for the group $\GammaN$
and define 
$$T_{\mathfrak{a}\mathfrak{b}}=\left\{\tfrac ac\mods 1, \smallabcd\in \Gamma_\infty \bs \sigma_\mathfrak{a}^{-1}\Gamma_0(N)\sigma_\mathfrak{b}/\Gamma_\infty \text{ and }c>0\right\}.$$
By \cite{PetRis}, Cor. 2.3 we have that for every $r\in T_{\mathfrak{ab}}$ there exists a unique pair $(c(r),a(r))$ such that $0\leq a(r)<c(r)$ and $a(r)/c(r)\equiv r \mods 1$. 

By \cite{kiralyoung}, Thm. 2.7 we have for two Atkin-Lehner cusps $\tfrac{1}{u_1}$ and $\tfrac{1}{u_2}$ that
\begin{equation}\label{eq explicit T_ab with kiral young}
     T_{\frac{1}{u_1},\frac 1{u_2}}=\left\{r=\frac{a}{c} :c>0,(a,c)=1, (c,N)=\frac{N(u_1,u_2)^2}{u_1u_2}\right\} \text { and }c(r)=c\sqrt{\frac{u_1u_2}{(u_1,u_2)^2}}.
\end{equation}
In particular
\begin{align}\label{eq T_ab for one cusp and infty}
    T_{\infty,\frac 1u}&=\left\{r=\frac{a}{c}:c>0,\ (a,c)=1, \ (c,N)=u\right\}\text { and }c(r)=c\sqrt{N/u},\\
\label{eq T_ab for twice the same cusp}
    T_{\frac 1u,\frac 1u}&=\left\{r=\frac{a}{c}:c>0,\ (a,c)=1,\  c\equiv 0\mods {N} \right\} \text { and }c(r)=c.
\end{align}

For $r\in T_{\mathfrak{a}\mathfrak{b}}$ we define the modular symbol attached to the two cusps $\mathfrak{a}$ and $\mathfrak{b}$ by
$$\langle r\rangle_\mathfrak{ab}=2\pi i \int_\mathfrak{b}^{\sigma_\mathfrak{a}r}\Re(f(z)\, \dd z).$$
This corresponds to $\langle a/c\rangle,$
when $a$ and $c$ are the respective entries in the matrix $\sigma_\mathfrak{a}\gamma \sigma_\mathfrak{b}^{-1}$. If $\mathfrak{a}=\mathfrak{b}=\infty,$ we simply write $\langle r\rangle$ as before.  

Between $\langle r\rangle$ and $\langle r\rangle_{\infty\mathfrak{b}}$ we have the relation
\begin{equation}\label{eq relation r infty a and r infty infty}
    \langle r\rangle_{\infty\mathfrak{b}}=\langle r\rangle_{\infty\infty}+2\pi i\int_{\mathfrak{b}}^{i\infty}\Re(f(z)\, \dd z).
\end{equation}

The modular symbol may be expressed as the difference of two antiderivatives, defined as 
$$A_\mathfrak{a}(z)=\int_{\mathfrak{a}}^zf(w)\, \dd w.$$
Note that in \cite{PetRis} $A_\mathfrak{a}(z)$ corresponds to the real part of our definition and is normalized differently. 
Then we have 
$$\int_{i\infty}^{\frac ac}f(z)\, \dd z = A_\mathfrak{a}(\gamma z)-A_\mathfrak{a}(z),$$
and therefore
\begin{equation} \label{eq mod symb with antiderivative}
\langle a/c \rangle = \pi i \left( A_\mathfrak{a}(\gamma z)-A_\mathfrak{a}( z)+\overline{A_\mathfrak{a}(\gamma z)}-\overline{A_\mathfrak{a}( z)}\right)\end{equation}
independently of $\mathfrak{a}$.

\begin{lem} 
Let $\gamma=\begin{psmallmatrix}
    a&b\\c&d
\end{psmallmatrix}.$
We have the bounds
\begin{enumerate} [(i)]
\item $\Re(A_\mathfrak{a}(z))\ll_{\varepsilon,f}\Im(\sigma_\mathfrak{a}^{-1}z)^{\varepsilon}+\Im(\sigma_\mathfrak{a}^{-1}z)^{-\varepsilon},$
\item $\langle a/c \rangle \ll_{\varepsilon,f} \Im(\sigma_\mathfrak{a}^{-1}\gamma z)^{\varepsilon}+\Im(\sigma_\mathfrak{a}^{-1}\gamma z)^{-\varepsilon}+\Im(\sigma_\mathfrak{a}^{-1}z)^{\varepsilon}+\Im(\sigma_\mathfrak{a}^{-1}z)^{-\varepsilon}.$
\end{enumerate}
\end{lem}
\begin{proof}
For $(i)$ see \cite{JorOSul}, (3.3) and (3.5). Then $(ii)$ follows by writing $\langle a/c \rangle$ as the difference $\Re(A_\mathfrak{a}(\gamma z))-\Re(A_\mathfrak{a}(z))$.
\end{proof}

\begin{prop}\label{prop bound mod symb}
We have the following bound for the modular symbol 
 $$\langle r \rangle_{\mathfrak{ab}}\ll_{f,\varepsilon} c(r)^\varepsilon+c(r)^{-\varepsilon}.$$
Furthermore
\[\langle a/c\rangle \ll_f \vert \log(\vert c\vert)\vert+1.\]
\end{prop}
\begin{proof}
\cite{PetRis}, Prop. 2.4 and 
\cite{Const}, Thm. 3.4. 
\end{proof}

\subsection*{Generating series}
Recall that we are interested in the dependency on $q$ in the $n$-th moment of modular symbols
$$\sum_{\substack{c\leq X\\(c,N)=u}}\sumst_{a\mods c}\langle a/c\rangle ^n.$$
Its generating series is given by 
$$ M_{u}^{(n)}(s)=\sum\limits_{\substack{(c,N)=u }}\sumst_{a\mods c}\frac{\langle a/c\rangle^n}{c^{2s}}.$$

It is closely related to the generating series for the modular symbol at two arbitrary cusps $L_{\mathfrak{ab}}^{(n)}(s,0,0)$ studied in \cite{PetRis}. For two cusps $\mathfrak{a}$ and $\mathfrak{b}$ we denote 
$$ L_{\mathfrak{ab}}^{(n)}(s)=\sum_{r\in T_{\mathfrak{ab}}}\frac{\langle r\rangle_{\mathfrak{ab}}^n}{c(r)^{2s}}.$$
Here the exponent $2s$ is chosen so that it fits nicely with the Eisenstein series later. 
Using Proposition \ref{prop bound mod symb} and \cite{Iw.TopicsAutoForms}, Prop. 2.8 we obtain that $L_\mathfrak{ab}^{(n)}(s)$ is absolutely convergent for $\Re(s)>1$ and uniformly convergent on compacta of $\Re(s)>1$. 
By \cite{PetRis}, Prop. 2.6 we furthermore have
\begin{align}
    L_{\mathfrak{ab}}^{(n)}(s)=(-1)^n\overline{L_\mathfrak{ab}^{(n)}(\bar s)} \ \text{ and }\
     L_\mathfrak{ab}^{(n)}(s)=(-1)^n  L_\mathfrak{ba}^{(n)}(s).\label{eq M^n relation with itself}
\end{align}
\begin{rem}
 For $\mathfrak{a}=\mathfrak{b}$ and $n$ odd it follows that $L^{(n)}_{\mathfrak{aa}}(s)=0$. This gives the asymptotics for the case $n$ odd and $u=N$ in Theorem \ref{thm main 1 introdution mod symb} and Theorem \ref{thm main general cusp}. 
\end{rem}

The relation between $L^{(n)}_{\infty\frac{1}{u}}(s)$ and $M^{(n)}_u(s)$ is established using \eqref{eq relation r infty a and r infty infty}.

\begin{lem}\label{lem realtion L_ab to arithmetic progressions} For $\Re(s)>1$ we have
    $$M_u^{(n)}(s)=\left(\frac{N}{u}\right)^s\sum_{k=0}^n \binom nk \left(2\pi i \int_{i\infty}^{\frac{1}{u}}\Re(f(z)\, \dd z) \right)^{n-k}L_{\infty\frac{1}{u}}^{(k)}(s).$$
 The equality holds for $\Re(s)>\frac12$ as an equation of meromorphic functions. 
    \end{lem}
\begin{proof}
By the definition of $M_u^{(n)}(s)$ and \eqref{eq T_ab for one cusp and infty} we have that 
$$M_u^{(n)}(s)=\sum_{r=\frac{a}{c}\in T_{\infty \frac 1u}}\frac{\langle a/c\rangle^n_{\infty\infty}}{c(r)^{2s}}\left(\frac{N}{u}\right)^s.$$
Together with \eqref{eq relation r infty a and r infty infty} this yields 
\begin{align*}
    M_u^{(n)}(s)=\left(\frac{N}{u}\right)^s\sum_{r\in T_{\infty \frac 1u}}\frac{\left(\langle r\rangle_{\infty\frac 1u}+2\pi i \int_{i\infty}^{1/u}\Re(f(z)\, \dd z)\right)^n}{c(r)^{2s}}.
\end{align*}
Using the binomial theorem and absolute convergence the claim follows. Since $L^{(k)}_{\infty\frac1u}(s)$ is meromorphic for $\Re(s)>\frac12$ by Lemma \ref{lem formula for constant fourier coeff petris two cusps}, the equality extends by meromorphic continuation. 
\end{proof}

\subsection*{Eisenstein series twisted by modular symbols}
To study $L_{\mathfrak{ab}}^{(n)}(s)$, we recognize it as the constant Fourier coefficient of a twisted Eisenstein series. 
These Eisenstein series were introduced by Goldfeld in \cite{Goldfeld1}, \cite{Goldfeld2} and are given by
 $$E_\mathfrak{a}^{(n)}(z,s)=\sum_{\gamma\in\Gamma_\mathfrak{a}\bs\Gamma_0(N)} \langle a/c\rangle ^n\Im(\sigma_\mathfrak{a}^{-1}\gamma z)^s $$
 is absolutely and uniformly convergent on compact subsets of $\Re(s)>1$.
 At the cusp $\mathfrak{b}$ it has the Fourier expansion 
 $$E_\mathfrak{a}^{(n)}(\sigma_bz,s)=\phi^{(n)}_{\mathfrak{ab}}(s)y^{1-s}+\sum_{m\neq 0}\phi^{(n)}_{\mathfrak{ab}}(s,m)\sqrt{y}K_{s-1/2}(2\pi|m|y)e(mx). $$
As shown in \cite{PetRis}, Sec. 2.3 we have 
\begin{equation}\label{eq relation M and E}
\phi_{\mathfrak{ab}}^{(n)}(s)=\pi^{1/2}\frac{\Gamma(s-1/2)}{\Gamma(s)}L_\mathfrak{ab}^{(n)}(s).\end{equation}
To study the twisted Eisenstein series and obtain information on its constant Fourier coefficient, we express it as a linear combination of Poincar\'e series involving antiderivatives.

By \eqref{eq mod symb with antiderivative} we obtain 
\begin{align}
    (\pi i)^{-n}\langle a/c \rangle^n
    &=  \sum_{j=0}^n\binom{n}{j} (-2\Re(A_\mathfrak{a}(z)))^{n-j} \sum_{k=0}^j\binom{j}{k} A_\mathfrak{a}(\gamma z)^k\overline{A_\mathfrak{a}(\gamma z)}^{j-k} \label{eq mod symbol to power n as antiderivatives}
,\end{align}
which leads us to define 
\[G^{(a,b)}_{\mathfrak{a},k;N}(z,s)\coloneqq\sum_{\gamma\in \Gamma_\mathfrak{a}\backslash\Gamma_0(N)}j_{\sigma_\mathfrak{a}^{-1}\gamma} (z)^{-k}\left(\frac{A_\mathfrak{a}(\gamma z)}{-2i}\right)^a\left(\frac{\overline{A_\mathfrak{a}(\gamma z)}}{2i}\right)^b  \Im(\sigma_\mathfrak{a}^{-1}\gamma z )^{s}.\]
For $\mathfrak{a}=\infty$ this matches $G_{A,B,k}(z,s)$ with $A=\{1,\ldots,1\}$, $|A|=a$ and $B=\{1,\ldots,1\}$, $|B|=b$ in \cite{Nor}, (4.2). 
If the weight $k$ equals zero, we omit it from the notation. We furthermore may omit the dependency on the cusp from the notation if it is clear from the context.

For $a=b=0$ this series coincides with the standard Eisenstein series
\[G^{(0,0)}_{\mathfrak{a},k;N}(z,s)=E_{\mathfrak{a},k;N}(z,s).\]
Furthermore we have
\begin{equation}\label{eq Gabl complex conjugate}
    \overline{G^{(a,b)}_{\mathfrak{a},k;N}(z,s)}=G^{(b,a)}_{\mathfrak{a},-k;N}(z,\bar s).
\end{equation}

Matching the notation in \cite{PetRis} we write for $n\geq 0$
\begin{equation}\label{eq D in terms of Gab0}
D_{\mathfrak{a};N}^{(n)}(z,s)=(-2\pi)^n\sum_{j=0}^n\binom{n}{j}(-1)^{j}G^{(j,n-j)}_{\mathfrak{a},0;N}(z,s).\end{equation}
From \eqref{eq Gabl complex conjugate} it follows that 
\begin{equation}\label{eq D^n complex conjugation}
    \overline{D_{\mathfrak{a};N}^{(n)}(z,s)}=(-1)^{n}D_{\mathfrak{a};N}^{(n)}(z,\bar s).
\end{equation}

To relate $G^{(a,b)}_{\mathfrak{a},k;N}(z,s)$ and $D_{\mathfrak{a};N}^{(n)}(z,s)$ to the twisted Eisenstein series, we use \eqref{eq mod symbol to power n as antiderivatives} and obtain 
\begin{align}
    E_\mathfrak{a}^{(n)}(z,s) 
    &= (2\pi i)^n \sum_{k=0}^n\binom{n}{k} i^k (-\Re(A_\mathfrak{a}(z)))^{n-k}  \sum_{j=0}^k\binom{k}{j} (-1)^j G^{(j,k-j)}_{\mathfrak{a};N}(z,s)\label{EQ E in terms of G}
\end{align}
and
\begin{equation*}
    E_\mathfrak{a}^{(n)}(z,s)=(-i)^n \sum_{k=0}^n\binom{n}{k} i^k (2\pi \Re(A_\mathfrak{a}(z)))^{n-k}  D_{\mathfrak{a};N}^{(k)}(z,s).
\end{equation*}

 The relation between $L_\mathfrak{ab}^{(n)}(s)$ and $D_{\mathfrak{a};N}^{(n)}(z,s)$ was made precise in \cite{PetRis} and is stated in Lemma \ref{lem formula for constant fourier coeff petris two cusps}. It is an important result for this work.

\subsection{A bound on Eisenstein series}

Lastly we prove a bound for Eisenstein series that is uniform in the level. It is the starting point for the bounds on vertical lines for $M_u^{(n)}(s)$ needed in Section \ref{s small moments}.

\begin{prop}\label{prop bounds L1 and L2 of standard Eisenstein Series}
   Let $D|N$, $f\in S_2(\Gamma_0(D))$ and $\mathfrak{a}$ be an Atkin-Lehner cusp of $\GammaN$. Let $s$ such that $\Re(s)>1/2$ and $\dist(s(1-s),\spec \Delta)\geq \varepsilon$. Then we have 
$$\|yf(z) E_{\mathfrak{a},k;N}(z,s)\|_{L^2}\ll_\varepsilon 1.$$
    Here the implicit constant is independent of $N$. 
\end{prop}

\begin{proof}
We proceed analogous to \cite{PetRis}, Lem. 3.1 and \cite{Nor} Lem. 4.12, following the steps of Colin de Verdi\`ere \cite{Verdiere}.

Let $Y$ be such that no two points in \[\{z \in \HH : \ 0<x<1,\ y>Y\}\]
are $\GammaN$-equivalent. We may choose $Y=2$ independently of $N$, since for all $\gamma\in\GammaN$ with $c\neq 0$ and all $y>1$ we have 
$$\Im(\gamma z)=\frac{y}{|cz+d|^2}\leq \frac{1}{c^2y}<1$$
and matrices $\gamma\in \GammaN$ with $c=0$ simply act as horizontal translations.

Choosing the scaling matrix $\sigma_\mathfrak{a}$ as in \eqref{eq choice atkin lehner and scaling matrix}, by \eqref{eq eisensteinseries cusp change for higher weight} we write 
$$E_{\infty,k;N}(z,s)=j_{\sigma_\mathfrak{a}}(z)^{-k}E_{\mathfrak{a},k;N}(\sigma_\mathfrak{a}z,s)=h(y)y^s+g(z,s),$$
where $g(z,s)\in L^2(\sigma_\mathfrak{a}^{-1}\GammaN\sigma_\mathfrak{a},k)$ and $h(y)\in C^\infty(0,\infty)$ is a smooth function that is 0 for $y\leq Y+1/2$ and $1$ for $y\geq Y+1$. Note that $h(y)$ is independent of $N$.  
Since $E_{\infty,k;N}(z,s)$ is an eigenfunction of the Laplacian with eigenvalue $\lambda(s)=s(1-s)$ we have 
$$(\Delta_k -\lambda(s))j_{\sigma_\mathfrak{a}}(z)^{-k}E_{\mathfrak{a},k;N}(\sigma_\mathfrak{a}z,s)=0.$$
Hence 
\begin{align*}
    (\Delta_k -\lambda(s))g(z,s)&=-(\Delta_k -\lambda(s))h(y)y^s\\
    &=\lambda (s)h(y)y^s- \Delta_k h(y)y^s \\
 &=\lambda(s)h(y)y^s+ y^2\left(h''(y)y^s+2sh'(y)y^{s-1}+s(s-1)h(y)y^{s-2}\right) \\
&= h''(y)y^{s+2}+2sh'(y)y^{s+1} . 
\end{align*}
Then 
$$g(z,s)=R_k(s)( h''(y)y^{s+2}+2sh'(y)y^{s+1}),$$
where $R_k(s)$ is the resolvent. Using the bound on the operator norm of the resolvent in Lemma \ref{lem op norm for res}, we obtain  
$$\|g(z,s)\|\leq \frac{\| h''(y)y^{s+2}+2sh'(y)y^{s+1}\|}{\dist (\lambda(s),\spec \Delta_k)}.$$
Since the eigenvalues of $\Delta_k$ are real, we have 
$$\dist (\lambda(s),\spec \Delta_k)\gg |\Im (\lambda (s))|+\varepsilon=(2\sigma -1)|t|+\varepsilon.$$
This yields 
\begin{align*}
\|g(z,s)\|&\ll \frac{\| h''(y)y^{s+2}+2sh'(y)y^{s+1}\|}{|t|+\varepsilon} \\
&\ll \frac{\| h''(y)y^{s+2}\|}{|t|+\varepsilon}+\frac{\|sh'(y)y^{s+1}\|}{|t|+\varepsilon}.\end{align*}
Note that $h'(y)$ and $h''(y)$ are only supported around $Y$. Therefore 
$$\|g(z,s)\|\ll_\varepsilon 1.$$
The distance from the spectrum $\varepsilon$ is independent of $N$ because of the uniform spectral gap. 
Using the exponential decay of $yf(z)$ we conclude  
\begin{align*}
   \| yf(z)E_{\mathfrak{a},k;N}(z,s)\|_{L^2}\ll_\varepsilon 1.
\end{align*}
\end{proof}

\section{Analysis of the components of the twisted Eisenstein series}\label{s Gab}
At the heart of the method in \cite{PetRis} and \cite{Nor} is a recursive relation of $D_{\mathfrak{a};N}^{(n)}(z,s)$ and $G^{(a,b)}_{\mathfrak{a},k;N}(z,s)$ respectively. In this section we present these recurrence relations. As a consequence we are able to give the pole order (or an upper bound on it) of $G^{(a,b)}_{\mathfrak{a},0;N}(z,s)$ and $D_{\mathfrak{a};N}^{(n)}(z,s)$ at $s=1$, explicitly compute the two leading coefficients in the singular expansion for $G^{(a,a)}_{\mathfrak{a},0;N}(z,s)$ and $D_{\mathfrak{a};N}^{(n)}(z,s)$ for $n$ even and give the $q$-dependency in the singular part of $D_{\infty;N}^{(n)}(z,s)$.

\subsection*{The Poincar\'e series $G^{(a,b)}_{\mathfrak{a},0;N}(z,s)$}
In \cite{Nor}, $G^{(a,b)}_{\mathfrak{a},0;N}(z,s)$ is only considered for the case $\mathfrak{a}=\infty$. It is straightforward to generalize all his results to an arbitrary cusp and we do not elaborate these considerations.
\begin{prop} 
The poles of $G^{(a,b)}_{\mathfrak{a},k;N}(z,s)$ are contained in $\spec \Delta_k$. In particular the series $G^{(a,b)}_{\mathfrak{a},k,N}(z,s)$ is regular for $\Re(s)>1$.
For $a+b>0$ we have at all regular points $G^{(a,b)}_{\mathfrak{a},k;N}(z,s)\in L^2(\Gamma_0(N),k)$. 
\end{prop}

\begin{proof}
    \cite{Nor}, Prop. 4.6.
\end{proof}

\begin{lem}\label{lem recurrence Gabl}
For $\Re (s)>1+a+b$ we have
\begin{align*}
    G^{(a,b)}_{\mathfrak{a},k;N}(z,s) =R_k(s)\biggl(-& aby^2f(z)\overline{f(z)}G^{(a-1,b-1)}_{\mathfrak{a},k;N}(z,s) \\
    +&(s-k/2)ayf(z)G^{(a-1,b)}_{\mathfrak{a},k-2;N}(z,s) \\
     +&(s+k/2)by\overline{f(z)}G^{(a,b-1)}_{\mathfrak{a},k+2;N}(z,s) \biggr). 
\end{align*}
This remains true for $\Re(s)>1/2$ as an equality of meromorphic functions. 
\end{lem}
\begin{proof}
   \cite{Nor}, Lem. 4.4 together with (4.3) and (4.4) and Cor. 4.7.
\end{proof}

For the weight zero case, we write the recursive relation in Lemma \ref{lem recurrence Gabl} in terms of the raising and lowering operators. 

\begin{lem} \label{lem recurrence Gab with raising and lowering}
For $\Re (s)>1+a+b$ we have
\begin{align*}
    G^{(a,b)}_{\mathfrak{a},0;N}(z,s)  =&R_0(s)\left(aby^2f(z)\overline{f(z)}G^{(a-1,b-1)}_{\mathfrak{a},0;N}(z,s)\right)\\
    &\qquad-R_0(s)\Bigl(ayf(z)L_0G^{(a-1,b)}_{\mathfrak{a},0;N}(z,s)\Bigr)\\
&\qquad +R_0(s)\left(by\overline{f(z)}K_0G^{(a,b-1)}_{\mathfrak{a},0;N}(z,s)\right).
\end{align*}
This remains true for $\Re(s)>1/2$ as an equality of meromorphic functions. 
\end{lem}
\begin{proof}
By \cite{Nor} Lem. 4.4 with (4.3) and (4.4) we have the following two relations.
\begin{align}
    K_kG^{(a,b)}_{k;N}(z,s)&=(s+k/2)G^{(a,b)}_{k+2;N}(z,s)-a yf(z)G^{(a-1,b)}_{k;N}, \label{EQ raising op}\\
    -L_kG^{(a,b)}_{k;N}(z,s)&=(s-k/2)G^{(a,b)}_{k-2;N}(z,s)-b y\overline{f(z)}G^{(a,b-1)}_{k;N}.\label{EQ lowering op}
\end{align}
In particular we can derive that 
\begin{align}
    sG^{(a,b)}_{2;N}(z,s)&=K_0G^{(a,b)}_{0;N}(z,s)+a yf(z)G^{(a-1,b)}_{0;N}, \label{EQ raising op wt 0/2}\\
   sG^{(a,b)}_{-2;N}(z,s) &=-L_0G^{(a,b)}_{0;N}(z,s)+by\overline{f(z)}G^{(a,b-1)}_{0;N}.\label{EQ lowering op wt 0/-2}
\end{align}
Together with Lemma \ref{lem recurrence Gabl} for $k=0$, this gives
the claimed expression and \cite{Nor}, Cor. 4.7 finishes the proof. 
\end{proof}

\begin{rem}\label{rem picture with the paths Gab}
By repeated application of Lemma \ref{lem recurrence Gab with raising and lowering} one can always represent $G^{(a,b)}_{N}(z,s)$
as a linear combination of expressions only involving resolvents, raising and lowering operators and $G^{(0,0)}_{N}(z,s)=E_{0,N}(z,s)$. We visualize this decomposition by looking at paths from the upper left to the lower right corner in a suitable diagram. Passing through an edge corresponds to the following operation.

         \begin{tikzpicture}
 \hspace{30pt}
  \draw   (-3.5, 2) node [circle,inner sep=1pt,fill=black,draw] {};
 \draw (-1.8, 0.1) node[circle]{$R_0\tilde f(z)\overline{\tilde f(z)}G^{(a-1,b-1)}_N$};
 \draw (-3.5, 2) edge[->,dashed, "$R_0\tilde f(z)L_0G^{(a-1,b)}_N$"] (-2, 2);
 \draw (-3.5, 2) edge["$R_0\overline{\tilde  f(z)}K_0G^{(a,b-1)}_N$"left,->,dashed] (-3.5, 0.5);
 \draw (-3.5, 2) edge[->] (-2, 0.5);
 \end{tikzpicture}
 
 We always start with a resolvent of weight $0$ and then from left to right we pick up $yf(z)L_0$,
from top to bottom, we pick up $\overline{yf(z)}K_0$ and on the diagonals $y^2f(z)\overline{f(z)}$.
For $G^{(a,b)}_N(z,s)$ we then consider all possible paths in an $a\times b$ square.  The representations of $G^{(3,3)}_{N}(z,s)$ and $G^{(4,3)}_{N}(z,s)$ are given below. 
\begin{center}
\begin{tikzpicture}

\draw(0.8,8.5) node[circle]{$G^{(3,3)}_{N}(z,s):$};

\draw  (0,8) node [circle,inner sep=1pt,fill=black,draw] {};
\draw (0,8) edge[dashed] (0,5);
\draw (1,8) edge[dashed] (1,5);
\draw (2,8) edge[dashed] (2,5);
\draw (3,8) edge[dashed] (3,5);

\draw (0,8) edge[dashed] (3,8);
\draw (0,7) edge[dashed] (3,7);
\draw (0,6) edge[dashed] (3,6);
\draw (0,5) edge[dashed] (3,5);

\draw [black, thick](0,8) --(3,5);
\draw (1,8) --(3,6);
\draw (2,8) --(3,7);
\draw (0,7) -- (2,5);
\draw (0,6) -- (1,5);

\draw(3.2,4.7) node[circle]{$E_{0;N}(z,s)$};

\draw(5.3,8.5) node[circle]{$G^{(4,3)}_{N}(z,s):$};

\draw  (4.5,8) node [circle,inner sep=1pt,fill=black,draw] {};
\draw (4.5,8) edge[dashed] (4.5,5);
\draw (5.5,8) edge[dashed] (5.5,5);
\draw (6.5,8) edge[dashed] (6.5,5);
\draw (7.5,8) edge[dashed] (7.5,5);
\draw (8.5,8) edge[dashed] (8.5,5);

\draw (4.5,8) edge[dashed] (8.5,8);
\draw (4.5,7) edge[dashed] (8.5,7);
\draw (4.5,6) edge[dashed] (8.5,6);
\draw (4.5,5) edge[dashed] (8.5,5);

\draw (4.5,8) --(7.5,5);
\draw (5.5,8) --(8.5,5);
\draw (6.5,8) --(8.5,6);
\draw (7.5,8) --(8.5,7);
\draw (4.5,7) -- (6.5,5);
\draw (4.5,6) -- (5.5,5);
\draw(8.7,4.7) node[circle]{$E_{0;N}(z,s)$};
\end{tikzpicture}
\end{center}
The last node is replaced by $E_{0;N}(z,s)$.
Furthermore each obtained expression needs to be multiplied by $a!b!$. 

From this visualization it is possible to read off the pole order of $G^{(a,b)}_{N}(z,s)$ at $s=1$. Continuous edges increase the pole order by one, coming from the constant projection of the resolvent. Dashed lines don't change the pole order since the constant projection of the resolvent $R_0 yf(z)L_0 h(z)$ (and analogously $R_0 \overline{yf(z)}K_0 h(z)$) by \eqref{eq raising lowering operator vanish for yf} equals
$$\langle yf(z)L_0 h(z),1\rangle=\langle h(z),K_{-2}\overline{yf(z)}\rangle =0.$$
The pole of the Eisenstein series $E_{0;N}(z,s)$ in the lower right corner only contributes to the total pole order if $a=b$. This is indicated by a thick line in the representation of $G^{(3,3)}_{N}(z,s)$. If $a\neq b$ all paths leading from the top left to the bottom right corner contain either $L_0$ or $K_0$. They annihilate the leading term in the singular expansion if it is constant. Since the residue of the Eisenstein series is indeed constant it therefore does not contribute to the pole order. Hence the total pole order is bounded by $\min(a,b)$ if $a\neq b$ and equals $a+1$ for $a=b$. This idea is made precise in the following Theorem. 
\end{rem}

\begin{rem}
Let $m$ be the number of expressions only involving resolvents, raising and lowering operators and $E_{0;N}(z,s)$ in the linear combination forming $G^{(a,b)}_{0;N}(z,s)$. From the above picture it is clear, that $m$ only depends on $a$ and $b$. In particular it does not depend on $N$ or $q$.
\end{rem}

\begin{thm}\label{thm pole order Gab0}
   At $s=1$ the series $G^{(a,a)}_{\mathfrak{a},0;N}(z,s)$ has a pole of order $a+1$ with constant leading term in its singular expansion.

    For $a\neq b$ the series $G^{(a,b)}_{\mathfrak{a},0;N}(z,s)$ has a pole of order at most $\min(a,b)$.
\end{thm}

\begin{proof}
    The first claim is \cite{Nor}, Thm. 4.10. For the case $a\neq b$ the upper bound $\min(a,b)+1$ on the pole order can be found in \cite{Nor}, Prop. 4.9. 
    
    For the second claim we assume without loss of generality that $a<b$. We proceed by induction on $a$. For the case $a=0$, we have by Lemma \ref{lem recurrence Gab with raising and lowering}
    $$G^{(0,1)}_N(z,s)=R_0(s)(y\overline{f(z)}K_0E_{0;N}(z,s)).$$
    The raising operator annihilates the pole coming from $E_{0;N}(z,s)$. The constant projection of the resolvent may contribute a pole as well, but using \eqref{eq raising lowering operator vanish for yf} and \eqref{eq raising lowering op self adjoint} it is equal to    
    $$\langle y\overline{f(z)} K_0E_{0;N}(z,s),1\rangle =\langle  E_{0;N}(z,s), L_2 yf(z)\rangle =0.$$
    Therefore $G^{(0,1)}_N(z,s)$ is regular at $s=1$. It is straightforward to show, that the same holds for  $G^{(0,b)}_N(z,s)$ for all $b\in \NN$.

Suppose now the claim is true for all pairs $(a-1,c)$ with $c>a-1$.
By Lemma \ref{lem recurrence Gab with raising and lowering} we have 
    \begin{align*}
        G^{(a,b)}_{N}(z,s)=& R_0(s) \left(aby^2f(z)\overline{f(z)}G^{(a-1,b-1)}_{N}(z,s)\right)\\
    &\qquad-R_0(s)\Bigl(ayf(z)L_0G^{(a-1,b)}_{N}(z,s)\Bigr)\\
&\qquad +R_0(s)\left(b y\overline{f(z)}K_0G^{(a,b-1)}_{N}(z,s)\right).
    \end{align*}
 
    The first summand has a pole of order at most $a$: for $a-1<b-1$, the pole order of $G^{(a-1,b-1)}_{N}(z,s)$ is at most $a-1$ by the induction hypothesis and an additional pole of order one may come from the constant projection of the resolvent. 
    
    Similarly for the second term: the pole order of $G^{(a-1,b)}_{N}(z,s)$ is at most $a-1$ and may increase by one from the constant projection of the resolvent. (One can show that this is not the case.)

    For the third term we consider two cases. If $b=a+1$, then $G^{(a,b-1)}_{N}(z,s)$ has a pole of order $a+1$. In this case, the leading coefficient is constant and hence annihilated by $K_0$. If $a<b-1$, by induction on $b$ we have that $G^{(a,b-1)}_{N}(z,s)$ has a pole of order at most $a$, and hence in both cases we have that $ y\overline{f(z)}K_0G^{(a,b-1)}_{N}(z,s)$ has a pole of order at most $a$. A priori the constant projection of the resolvent increases the pole order by one, but using the adjointness properties of the raising and lowering operators and \eqref{eq raising lowering operator vanish for yf} we have
    $$\langle y\overline{f(z)}K_0G^{(a,b-1)}_{N}(z,s),1\rangle =\langle G^{(a,b-1)}_{N}(z,s), L_2 yf(z) \rangle=\langle G^{(a,b-1)}_{N}(z,s),0 \rangle=0.$$
    Hence the third summand also has a pole of order at most $a$. 
\end{proof}

As a consequence of the adjointness property of the resolvent, we establish a relation similar to Proposition \ref{prop E series inner product level change}. 

\begin{cor}\label{cor Gab inner product level change}
Let $N=qD$ and let $\phi$ be an automorphic form of weight $k$ for $\Gamma_0(D)$, rapidly decaying at $\infty$.
    Then 
    $$\langle \phi(z), G^{(a,b)}_{\infty,k;N}(z,\bar s)\rangle_{N} =\langle \phi(z),G^{(a,b)}_{\infty,k;D}(z,\bar s)\rangle_D. $$
\end{cor}
\begin{proof}
We repeatedly use Lemma \ref{lem recurrence Gabl} to write $G^{(a,b)}_{\infty,k;N}(z,s)$ as a linear combination of resolvents, multiplications by $yf(z)$ or $y\overline{f(z)}$ applied to the standard Eisenstein series $E_{\infty,k;N}(z,s)$. Repeatedly using Lemma \ref{lem resolvent self adjoint}, we move all resolvents and multiplications by $yf(z)$ or $y\overline{f(z)}$ to the left side of the inner product. Applying Proposition \ref{prop E series inner product level change} and reversing all the above steps to reconstruct $G^{(a,b)}_{\infty,k;D}(z,\bar s)$ on the right side of the inner product shows the claim.  
\end{proof}

Next we compute the $q$-dependency of the leading coefficients of $G^{(a,a)}_{\mathfrak{b};N}(z,s)$ using the theory developed in Section \ref{s E series and Atkin Lehner thy}. 
Recall that 
\begin{equation*}
    \tilde q=q\prod_{\substack{p\mid q\\p\nmid D}}\left(1+\tfrac1p\right).\end{equation*}
\begin{thm}\label{thm leading coefficients Gaa0}
Let $D$ be squarefree, $f\in S_2(\GammaD)$ be a newform, $N=qD$ and $\mathfrak{b}=\frac{1}{vw}$, where $v|D$ and $w|q$ are such that $(vw,\tfrac {N}{vw})=1$ and $(\tfrac qw,D)=1$. In the singular expansion
\begin{equation*}
    G^{(a,a)}_{\mathfrak{b},0;N}(z,s)=c_{a,a,\mathfrak{b}}(s-1)^{-(a+1)}+c'_{a,a,\mathfrak{b}}(z)(s-1)^{-a}+O\big((s-1)^{-(a-1)}\big),
\end{equation*}
the coefficients are given by
\begin{align*}
    c_{a,a,\mathfrak{b}}&=\frac{1}{\tilde q}\frac{(a!)^2\|f\|^{2a}_D}{\volD^{a+1}}, \\
     c_{0,0,\mathfrak{b}}'(z)&=c_{\mathfrak{b},N}'(z),\\
c_{a,a,\mathfrak{b}}'(z)&=\frac{1}{\tilde q}\frac{(a!)^2\|f\|_D^{2a-2}}{\volD^a}\Bigg(  \langle \tilde f\bar{\tilde f}c'_{D}(z),1\rangle_D-\frac{\|f\|_D^2(a+\log\left(\frac qw\right))}{\volD}  \\ 
  &\qquad\qquad\qquad\qquad\qquad \qquad+(a-1)\frac{\langle R_0^{\reg}\tilde f\bar{\tilde f},\tilde f\bar{\tilde f}\rangle_D}{\|f\|_D^2}+R_0^{\reg}(y^2f(z)\overline{f(z)})\Bigg).
\end{align*}
Here $c_{\mathfrak{b};N}'(z)$ and $c'_D(z)$ are defined as in Proposition \ref{prop laurent expansion standard eisenstein series level N}.
\end{thm}

\begin{proof}
We show the claim by induction on $a$. For the base case we have by Proposition \ref{prop laurent expansion standard eisenstein series level N}
$$G^{(0,0)}_{\mathfrak{b};N}(z,s)=E_{\mathfrak{b},0;N}(z,s)=\frac{1}{\volN}(s-1)^{-1}+c'_{0,0,\mathfrak{b}}(z)+O(s-1),$$
where $c_{0,0,\mathfrak{b}}'(z)=c_{\mathfrak{b},N}'(z)$.

Assume the claim for $G^{(a-1,a-1)}_{\mathfrak{b};N}(z,s)$. By Lemma \ref{lem recurrence Gab with raising and lowering} we have 
$$G^{(a,a)}_{\mathfrak{b};N}(z,s)=a^2R_0( \tilde f\bar{\tilde f}G^{(a-1,a-1)}_{\mathfrak{b};N}(z,s))-aR_0(\tilde fL_0G^{(a-1,a)}_{\mathfrak{b};N}(z,s))+aR_0(\bar{\tilde f}K_0G^{(a,a-1)}_{\mathfrak{b};N}(z,s)).$$
As we have seen in the proof of Theorem \ref{thm pole order Gab0}, for the second and third summand the constant projection in the spectral decomposition of the resolvent is annihilated by the raising or lowering operator. They hence only have a pole of order at most $a-1$ coming from $G^{(a-1,a)}_{\mathfrak{b};N}(z,s)$ and $G^{(a,a-1)}_{\mathfrak{b};N}(z,s)$ respectively. 

In particular, the pole of order $a+1$ and the coefficients $c_{a,a,\mathfrak{b}}$ and $c'_{a,a,\mathfrak{b}}(z)$ only come from the first summand. With the proper normalization of the constant function, the leading coefficient given by the constant projection of the resolvent is
$$c_{a,a,\mathfrak{b}}=a^2\frac{\left\langle \tilde f\bar{\tilde f} c_{a-1,a-1,\mathfrak{b}},1\right\rangle_N}{\volN}=\frac{a^2\|f\|^2_Nc_{a-1,a-1,\mathfrak{b}}}{\volN}=\frac{(a!)^2\|f\|_N^{2a}}{\volN^{a+1}}.$$
Note that the Laurent expansion at $s=1$ of the factor $\frac{1}{s(s-1)}$ in the constant projection of the resolvent in \eqref{eq defi resolvent without constant projection} is given by 
$$\frac{1}{s(s-1)}=\sum_{i\geq 0}(-1)^i (s-1)^{i-1}.$$ Therefore we obtain for the second coefficient
\begin{align*}  
c_{a,a,\mathfrak{b}}'(z)=&a^2\!\!\left(\frac{\left\langle \tilde f\bar{\tilde f} c'_{a-1,a-1,\mathfrak{b}}(z),1\right\rangle_N}{\volN}+R_0^{\reg}(y^2f(z)\overline{f(z)}c_{a-1,a-1,\mathfrak{b}})-\frac{\left\langle \tilde f\bar{\tilde f} c_{a-1,a-1,\mathfrak{b}},1\right\rangle_N}{\volN}\right)\\
=&\frac{a^2\left\langle \tilde f\bar{\tilde f} c'_{a-1,a-1,\mathfrak{b}}(z),1\right\rangle_N}{\volN}+\frac{(a!)^2\|f\|_N^{2a-2}}{\volN^{a}}\left(R_0^{\reg}(y^2f(z)\overline{f(z)})-\frac{\|f\|_N^2}{\volN}\right).\\
\end{align*}
We compute $c'_{1,1,\mathfrak{b}}(z)$ using Corollary \ref{cor inner product ff e at general cusp with atkin lehner thy}:
\begin{align*}  
c_{1,1,\mathfrak{b}}'(z)
=&\frac{\langle \tilde f\bar{\tilde f} c'_{0,0,\mathfrak{b}}(z),1\rangle_N}{\volN}+\frac{R_0^{\reg}(y^2f(z)\overline{f(z)})}{\volN}-\frac{\|f\|_N^2}{\volN^2} \\
=&\frac{\langle \tilde f(z) \overline{\tilde f(z)},c'_{D}(z)\rangle_D-\log \left(\frac qw\right)\frac{\|f\|^2_D}{\volD}}{\volN}+\frac{R_0^{\reg}(y^2f(z)\overline{f(z)})}{\volN}-\frac{\|f\|_N^2}{\volN^2} .\\
\end{align*}
Recursively replacing $c'_{a-1,a-1,\mathfrak{b}}(z)$ in the above yields 
\begin{align*}
c_{a,a,\mathfrak{b}}'(z)=\frac{(a!)^2\|f\|_N^{2a-2}}{\volN^a}\Bigg(  \langle &\tilde f\bar{\tilde f}c'_{D}(z),1\rangle_D-\frac{\|f\|_D^2\log\left(\frac qw\right)}{\volD}-a\frac{\|f\|_N^2}{\volN}  \\ 
  &+(a-1)\frac{\langle R_0^{\reg}\tilde f\bar{\tilde f},\tilde f\bar{\tilde f}\rangle_N}{\|f\|_N^2}+R_0^{\reg}(y^2f(z)\overline{f(z)})\Bigg).
\end{align*}
Together with $$\volN=\tilde q\volD,\ \langle R_0 \tilde f\bar{\tilde f}, \tilde f\bar{\tilde f}\rangle_N=\tilde q \langle R_0 \tilde f\bar{\tilde f}, \tilde f\bar{\tilde f}\rangle_D\text{ and }\|f\|^2_N=\tilde q \|f\|_D^2$$ we obtain the claimed second coefficient. 
\end{proof}

\subsection*{Consequences for $D_{\mathfrak{a};N}^{(n)}(z,s)$}\label{s D^n}

In the following it is preferable not to decompose each $G^{(a,b)}_{\mathfrak{a};N}$ individually but to rather keep them grouped together (as they are for example in $D_{\mathfrak{a};N}^{(n)}(z,s)$). We only decompose selected $G^{(a,b)}_{\mathfrak{a};N}$ once all other reduction methods have been exhausted. In this context the analogue of the recursive relation in Lemma \ref{lem recurrence Gab with raising and lowering} for $D_{\mathfrak{a};N}^{(n)}(z,s)$ is particularly important.

Recall the definition of the operators $L^{(1)}$ and $L^{(2)}$ from \eqref{eq defi L^1} and \eqref{eq defi L^2}.  

\begin{prop}\label{prop bounds for D and L1D}
   Let $n>0$ and $\mathfrak{a}$ be an Atkin-Lehner cusp of $\GammaN$. The function $D_{\mathfrak{a};N}^{(n)}(z,s)$ admits meromorphic continuation to $\Re(s)\geq 1/2+\varepsilon$. For $1/2+\varepsilon\leq \Re(s)\leq 2$ and $s(s-1)$ away from $\spec(\Delta_0)$, the functions $D_{\mathfrak{a};N}^{(n)}(z,s)$ and $L^{(1)}D_{\mathfrak{a};N}^{(n)}(z,s)$ are smooth and square integrable and we have
   \begin{align*}
       \|D_{\mathfrak{a};N}^{(n)}(z,s)\|_{L^2}&\ll_{n,f,\varepsilon} 1, \\
       \|L^{(1)}D_{\mathfrak{a};N}^{(n)}(z,s)\|_{L^2}&\ll_{n,f,\varepsilon} |s|.
   \end{align*}
   Here the implied constants are independent of $N$. 
\end{prop}

\begin{proof}
This is \cite{PetRis}, Thm. 4.4 and Lem. 4.3.
To make the dependency on $N$ clear, we give an outline of the main steps in their proof. 

The result follows by induction on $n$. For the base case, 
we note that Proposition \ref{prop bounds L1 and L2 of standard Eisenstein Series} together with \eqref{eq Esienstein with raising op} and \eqref{eq Esienstein with lowering op} implies 
\begin{align}
\|L^{(1)}E_{\mathfrak{a},0;N}(z,s)\|_{L^2}&\ll_\varepsilon |s|,\label{eq bound for L1E} \\
\|L^{(2)}E_{\mathfrak{a},0;N}(z,s)\|_{L^2}&\ll_\varepsilon 1.\label{eq bounds for L2E}
\end{align}
The inductive step is concluded using the analogue of the recursive relation in Lemma \ref{lem recurrence Gabl}, stated in Lemma \ref{lem PetRis recursive relation D} below and the bounds on the operator norm of the resolvent given in Lemma \ref{lem op norm for res}. Note that the latter bound only depends on the spectral gap and is independent of the level $N$.  
\end{proof}

The recurrence formula for $D_{\mathfrak{a};N}^{(n)}(z,s)$ is of the following shape. 
\begin{lem}\label{lem PetRis recursive relation D}
Set $D_{\mathfrak{a};N}^{(-1)}(z,s)=0$. For $\Re(s)>1/2$ and $n\geq 1$ we have
    $$D_{\mathfrak{a};N}^{(n)}(z,s)=R_0(s)\left(\binom{n}{1}L^{(1)}D_{\mathfrak{a};N}^{(n-1)}(z,s)+\binom{n}{2}L^{(2)}D_{\mathfrak{a};N}^{(n-2)}(z,s)\right).$$
\end{lem}
\begin{proof}
    \cite{PetRis}, Cor. 4.5. Note that their definition of the resolvent equals minus our definition. Alternatively the formula follows directly from Lemma \ref{lem recurrence Gab with raising and lowering}. 
\end{proof}

\begin{rem}
    Similarly to Remark \ref{rem picture with the paths Gab},
    we interpret $D_{\mathfrak{a};N}^{(n)}(z,s)$ as a picture of paths. By \eqref{eq D in terms of Gab0} we can express it in terms of $G^{(a,b)}_{\mathfrak{a};N}(z,s)$. To determine the pole order, consider the following picture, displayed for $D_{\mathfrak{a};N}^{(3)}(z,s)$ and $D_{\mathfrak{a};N}^{(4)}(z,s)$.

\begin{center}

\begin{tikzpicture}

\draw (-3, 5.3) node[circle]{$R_0L^{(1)}$};
\draw (-3, 5) edge[->,dashed] (-2, 5);
\draw (-3, 5) edge[->,dashed] (-3, 4);

\draw (-0.5, 5.3) node[circle]{$R_0L^{(2)}$};
\draw (-0.5, 5) edge[->] (0.5, 4);

\draw [dashed] (0,0)--(3,0);
\draw [dashed](1,1)--(3,1);
\draw [dashed](2,2)--(3,2);

\draw[dashed](1,1)--(1,0);
\draw[dashed](2,2)--(2,0);
\draw[dashed](3,3)--(3,0);

\draw(1,1)--(2,0);
\draw(2,2)--(3,1);
\draw(2,1)--(3,0);

 \draw   (0,0) node [circle,inner sep=1pt,fill=black,draw] {};
  \draw   (1,1) node [circle,inner sep=1pt,fill=black,draw] {};
   \draw   (2,2) node [circle,inner sep=1pt,fill=black,draw] {};
    \draw   (3,3) node [circle,inner sep=1pt,fill=black,draw] {};
      \draw   (3,-0.3) node [circle] {$E_{\mathfrak{a},0;N}(z,s)$};
 \draw   (-1,2.7) node [circle] {$D_{\mathfrak{a};N}^{(3)}(z,s)=$};
  \draw   (-0.9,0) node [circle] {$-G^{(3,0)}_{\mathfrak{a};N}$};
    \draw   (-0.1,1) node [circle] {$+3G^{(2,1)}_{\mathfrak{a};N}$};
    \draw   (0.9,2) node [circle] {$-3G^{(1,2)}_{\mathfrak{a};N}$};
    \draw   (2,3) node [circle] {$+G^{(0,3)}_{\mathfrak{a};N}$};

\draw [dashed] (6,0)--(10,0);
\draw [dashed](7,1)--(10,1);
\draw [dashed](8,2)--(10,2);
\draw [dashed](9,3)--(10,3);

\draw[dashed](7,1)--(7,0);
\draw[dashed](8,2)--(8,0);
\draw[dashed](9,3)--(9,0);
\draw[dashed](10,4)--(10,0);

\draw(7,1)--(8,0);
\draw[thick](8,2)--(10,0);
\draw(8,1)--(9,0);
\draw(9,3)--(10,2);
\draw(9,2)--(10,1);

 \draw   (6,0) node [circle,inner sep=1pt,fill=black,draw] {};
  \draw   (7,1) node [circle,inner sep=1pt,fill=black,draw] {};
   \draw   (8,2) node [circle,inner sep=1pt,fill=black,draw] {};
    \draw   (9,3) node [circle,inner sep=1pt,fill=black,draw] {};
\draw   (10,4) node [circle,inner sep=1pt,fill=black,draw] {};

      \draw   (10,-0.3) node [circle] {$E_{\mathfrak{a},0;N}(z,s)$};
 \draw   (5.5,3.7) node [circle] {$D_{\mathfrak{a};N}^{(4)}(z,s)=$};
 
  \draw   (5.1,0) node [circle] {$G^{(4,0)}_{\mathfrak{a};N}$};
    \draw   (5.9,1) node [circle] {$-4G^{(3,1)}_{\mathfrak{a};N}$};
    \draw   (6.9,2) node [circle] {$+6G^{(2,2)}_{\mathfrak{a};N}$};
    \draw   (8,3) node [circle] {$-4G^{(1,3)}_{\mathfrak{a};N}$};
        \draw   (9,4) node [circle] {$+G^{(0,4)}_{\mathfrak{a};N}$};   

\end{tikzpicture}
    \end{center}

We consider the paths starting from all black nodes, that are going right, down or downright until they reach $E_{\mathfrak{a},0;N}(z,s)$ in the lower right corner.
Omitting the binomial coefficients, we interpret the edges as the operators $L^{(1)}$ and $L^{(2)}$ as indicated. 
As before the edges that increase the pole order are continuous lines and the dotted lines do not change the pole order. The Eisenstein series only contributes an extra pole order, if $G^{(a,a)}_{\mathfrak{a};N}(z,s)$ is part of the decomposition of $D_{\mathfrak{a};N}^{(n)}(z,s)$, i.e. for $n$ even. This is marked by a thick black line in the picture for $D_{\mathfrak{a};N}^{(4)}(z,s)$. 
\end{rem}

The resulting observations on the pole order match \cite{PetRis}, Thm. 4.8. We are able to extend their result by the computation of the second coefficient in the singular expansion of $D_{\mathfrak{a};N}^{(n)}(z,s)$ for even $n$.

\begin{cor}\label{cor pole order and leading coeff D^n}
Let $D$ be squarefree, $f\in S_2(\GammaD)$ be a newform, $N=qD$ and $\mathfrak{a}=\frac{1}{vw}$, where $v|D$ and $w|q$ are such that $(vw,\tfrac {N}{vw})=1$ and $(\tfrac qw,D)=1$. The series $D_{\mathfrak{a};N}^{(n)}(z,s)$ has a pole of order $\frac{n}{2}+1$ for $n$ even and at most $\frac{n-1}{2}$ for n odd. For $n$ even the leading two coefficients in the singular expansion are given by 
    \begin{equation*}
         D_{\mathfrak{a};N}^{(n)}(z,s)=\frac{C_{n,\mathfrak{a}}}{\tilde q}(s-1)^{-(\frac{n}{2}+1)}+\frac{C'_{n,\mathfrak{a}}(z)}{\tilde q}(s-1)^{-\frac{n}{2}}+O\big((s-1)^{-(\frac{n}{2}-1)}\big),
    \end{equation*}
   where 
   \begin{align*}
        C_{n,\mathfrak{a}}&=\frac{(-4\pi^2)^{\frac n2} n!\|f\|^{n}_D}{\volD^{n/2+1}}, \\
     C_{0,\mathfrak{a}}'(z)&=\tilde q c_{\mathfrak{a};N}'(z),  \\
        C_{n,\mathfrak{a}}'(z)&= \frac{(-4\pi^2)^{\frac n2}n!\|f\|_D^{n-2}}{\volD^{n/2}}\Bigg(  \langle \tilde f\bar{\tilde f}c'_{D}(z),1\rangle_D-\frac{\|f\|_D^2(\frac n2+\log\left(\frac qw\right))}{\volD}  \\ 
  &\qquad\qquad\qquad\qquad \qquad\qquad+\left(\tfrac n2-1\right)\frac{\langle R_0^{\reg}\tilde f\bar{\tilde f},\tilde f\bar{\tilde f}\rangle_D}{\|f\|_D^2}+R_0^{\reg}(y^2f(z)\overline{f(z)})\Bigg),
   \end{align*}
 with $c_{\mathfrak{a};N}'(z)$ and $c'_D(z)$ as defined in Proposition \ref{prop laurent expansion standard eisenstein series level N}. 
    In particular $C_{n,\mathfrak{a}}$ for all $\mathfrak{a}$ and $C_{n,\infty}'(z)$ for $n>0$ are independent of $q$.
\end{cor}

\begin{proof}
    The claim about the pole order follows directly from \eqref{eq D in terms of Gab0} and Theorem \ref{thm pole order Gab0}. It also follows, that for $n$ even the leading two coefficients of $D_{\mathfrak{a};N}^{(n)}(z,s)$ are the leading two coefficients in the singular expansion of $G^{(\frac n2,\frac n2)}_{\mathfrak{a};N}(z,s)$, which are given by Theorem \ref{thm leading coefficients Gaa0}.
\end{proof}

\begin{prop}\label{prop sing part D^n independent of q}
We denote the singular part in the singular expansion of $D^{(n)}_{\infty;N}(z,s)$ at $s=1$ by $\Sing_{s=1} D_{\infty;N}^{(n)}(z,s)$ and the constant term by $ \CT_{s=1}  D_{\infty;N}^{(n)}(z,s)$. Then the singular expansion of $D_{\infty;N}^{(n)}(z,s)$ at $s=1$ equals 
 \[ D_{\infty;N}^{(n)}(z,s)=\frac{1}{\tilde q}\Sing_{s=1} D_{\infty;D}^{(n)}(z,s)+ \CT_{s=1}  D_{\infty;N}^{(n)}(z,s)+  O(s-1).\]
\end{prop}
\begin{proof}
We show the claim by induction. The claim is trivially true for $D_{\infty;N}^{(1)}(z,s)$ since it is regular, and true for $D_{\infty;N}^{(2)}(z,s)$ by Corollary \ref{cor pole order and leading coeff D^n}.

Assume the claim holds for all $k\leq n-1$. By Lemma \ref{lem PetRis recursive relation D} we have
     $$D_{\infty;N}^{(n)}(z,s)=R_0(s)\left(\binom{n}{1}L^{(1)}D_{\infty;N}^{(n-1)}(z,s)+\binom{n}{2}L^{(2)}D_{\infty;N}^{(n-2)}(z,s)\right).$$
Using the spectral decomposition of the resolvent in \eqref{eq defi resolvent without constant projection}, we rewrite this as 
\begin{align*}
     D_{\infty;N}^{(n)}(z,s)&=\frac{\left\langle \binom{n}{1}L^{(1)}D_{\infty;N}^{(n-1)}(z,s)+\binom{n}{2}L^{(2)}D_{\infty;N}^{(n-2)}(z,s),1\right\rangle }{\volN s(s-1)} \\
     &\qquad\qquad\qquad+R_0^{\reg}(s)\left(\binom{n}{1}L^{(1)}D_{\infty;N}^{(n-1)}(z,s)+\binom{n}{2}L^{(2)}D_{\infty;N}^{(n-2)}(z,s)\right).
\end{align*}
Since $R^{\reg}_0(s)$ does not change the pole order, the claim holds for the second summand by the induction hypothesis. 
For the first summand we write $D_{\infty;N}^{(n-1)}(z,s)$ and $D_{\infty;N}^{(n-2)}(z,s)$ as a linear combination of $G^{(a,b)}_{\infty,0;N}(z,s)$ using \eqref{eq D in terms of Gab0}. Then the claim follows for the first summand by using Corollary \ref{cor Gab inner product level change} and the relation $\volN=\tilde q \volD$. 
\end{proof}

Lastly, we explicitly compute the third coefficient of $D_{\infty;N}^{(2)}(z,s)$ in its singular expansion at $s=1$. This coefficient is needed in Section \ref{s: M^n}, where we compute the full main term of the fourth moment to illustrate what further coefficients of higher moments look like.

\begin{prop}\label{prop third coefficient D2} Let $N=qD$ and $f\in S_2(\Gamma_0(D))$ be a newform. 
In the Laurent expansion at $s=1$ of $D_{\infty;N}^{(2)}(z,s)$
$$ D_{\infty;N}^{(2)}(z,s)=\frac{C_2}{\tilde q}(s-1)^{-2}+\frac{C'_2(z)}{\tilde q}(s-1)^{-1}+C''_2(z)+O(s-1)$$
the coefficients $C_2$ and $C'_2(z)$ are as in Corollary \ref{cor pole order and leading coeff D^n} and the constant coefficient is given by 
    \begin{align*}
  C''_2(z)&=8\pi^2\Bigg(2\Re(R_0\tilde fL_0R_0\tilde fL_0 c_N'(z))+2\Re(R_0\tilde fL_0R_0\bar{\tilde f}K_0c_N'(z))-R_0^{\reg}(1)\big(\tilde f\overline{\tilde f}c'_N(z)\big)  \\ 
  &\qquad\qquad\quad  -\frac{\langle \tilde f\bar{\tilde f},c_D''(z)\rangle_D}{\volN} +\frac{\langle \tilde f\bar{\tilde f},c_D'(z)\rangle_D}{\volN}-\frac{\|f\|_D^2}{\volD\volN} -\frac{\partial_sR_0^{\reg}(1)(\tilde f \overline{\tilde f})}{\volN} \Bigg).
  \end{align*}
\end{prop}
\begin{proof}
  
To calculate the constant coefficient $C''_2(z)$, we write $D^{(2)}_{\infty;N}(z,s)$ by its definition as
$$D_{\infty;N}^{(2)}(z,s)=(2\pi)^2\left(G^{(0,2)}_{N}(z,s)-2G^{(1,1)}_{N}(z,s)+G^{(2,0)}_{N}(z,s)\right).$$
 $G^{(0,2)}_{N}(z,s)$ and $G^{(2,0)}_{N}(z,s)$ are regular. Their contribution is the respective leading term, given by 
$$2R_0\bar{\tilde f}K_0R_0\bar{\tilde f}K_0 c_N'(z)\text{ and } 2R_0\tilde fL_0R_0\tilde fL_0 c_N'(z)$$
respectively. 
Using \eqref{eq loweing operator is minus complex conjugate raising operator}, this gives the first term in $C''_2(z)$.

For \begin{equation}\label{eq decomposition G11}
-2G^{(1,1)}_{N}(z,s)=-2R_0\tilde f\bar{\tilde f}E_{0;N}(z,s)+2R_0\tilde fL_0G^{(0,1)}_{N}(z,s)-2R_0\bar{\tilde f}K_0G^{(1,0)}_{N}(z,s)\end{equation}
the last two summands again contribute their leading coefficients
$$2R_0\tilde fL_0R_0\bar{\tilde f}K_0c_N'(z)\text{ and } 2R_0\bar{\tilde f}K_0R_0 \tilde fL_0c_N'(z),$$
giving the second term of $C''_2(z)$.

The first summand in \eqref{eq decomposition G11} has a pole of order 2 coming from the constant projection of the resolvent and the pole of the Eisenstein series. Using again the Taylor expansion of the coefficient $\frac{1}{s(s-1)}$ in the constant projection of the resolvent, we obtain that its contribution to $C''_2(z)$ is given by
\begin{align*}    
-2\Bigg(&\frac{\langle \tilde f\bar{\tilde f},c_N''(z)\rangle_N}{\volN} -\frac{\langle \tilde f\bar{\tilde f},c_N'(z)\rangle_N}{\volN}+\frac{\|f\|_D^2}{\volD\volN} \\ &\qquad\qquad +R_0^{\reg}(1)(y^2f(z)\overline{f(z)}c'_N(z))+\frac{\partial_sR_0^{\reg}(1)(y^2f(z)\overline{f(z)})}{\volN}\Bigg).\end{align*}
Together with Proposition \ref{prop E series inner product level change} to change the level of the inner products to $D$, this gives the claimed coefficient. 
\end{proof}

\section{Poles and leading coefficients of the generating series}\label{s: M^n}

In this section we compute the leading two coefficients in the singular expansion of our generating series $M_u^{(n)}(s)$ for $n$ even and the dependency on $q$ and $(q,u)$ for all coefficients and all $n$. We furthermore compute the full singular part of $M_N^{(4)}(s)$.
This section crucially uses an explicit formula due to Petridis and Risager for $L_{\mathfrak{ab}}^{(n)}(s)$, the constant Fourier coefficient of 
$E_\mathfrak{a}^{(n)}(\sigma_\mathfrak{b}z,s)$. As a consequence of this formula, we write $M_u^{(n)}(s)$ in terms of a certain $\Psi_{\mathfrak{ab}}^{(k)}(s)$, whose properties we analyse at the beginning of this section.

As in \cite{PetRis}, Thm. 5.2 we define the following. 
\begin{defi}\label{def psi}
Setting $D^{(-1)}_{\mathfrak{a};N}(z,s)=0$, for $n\geq 1$ we define 
\begin{align*}
       \Psi_{\mathfrak{ab}}^{(n)}(s) &=\frac{1}{2s-1}\!\int\limits_{\Gamma_0(N)\bs \HH}\!\!E_{\mathfrak{b},0;N}(z,s)\left(\binom{n}{1}L^{(1)}D_{\mathfrak{a};N}^{(n-1)}(z,s)+\binom{n}{2}L^{(2)}D_{\mathfrak{a};N}^{(n-2)}(z,s)\right) \dd\mu (z)  
    \end{align*}
and set $\Psi_\mathfrak{ab}^{(0)}(s)$ to be the respective entry in the standard scattering matrix\footnote{See \cite{Iw.TopicsAutoForms}, Chap. 13.5. for its definition.}. 
\end{defi}

From \cite{PetRis}, Lem. 5.3 we have the following bound for $\Psi_{\infty \frac 1u}^{(n)}(s)$.
\begin{lem}\label{lem bounds for psi}
    Fix $n\geq 1$. For $1/2+\varepsilon\leq \Re(s)\leq 2$ and $s(1-s)$ bounded away from $\spec \Delta_0$, we have the bound 
$$\Psi_{\infty \frac 1u}^{(n)}(s)\ll_{n,\varepsilon} 1.$$
Here the implied constant is independent of $N$.
\end{lem}

\begin{proof}
This is \cite{PetRis}, Lem. 5.3. We give a brief outline of the proof to keep track of the dependency on $N$.

By definition of $\Psi_{\infty,\frac 1u}^{(n)}(s)$ it is enough to show for all $k\in \NN$ that
\begin{align*}
    &\langle E_{\frac 1u, 0;N}, L^{(1)}D_{\infty;N}^{(k)}(z,\bar s)\rangle_N \ll |s|, \\
    &\langle E_{\frac 1u, 0;N}, L^{(2)}D_{\infty;N}^{(k)}(z,\bar s)\rangle_N \ll 1.
\end{align*}
This follows by using the adjointness of $L^{(1)}$, the consequence of the bounds in Proposition \ref{prop bounds L1 and L2 of standard Eisenstein Series} as stated in \eqref{eq bound for L1E} and \eqref{eq bounds for L2E}, Proposition \ref{prop bounds for D and L1D} and Cauchy-Schwarz.     
\end{proof}

\begin{prop}\label{prop psi all coeffs} 
   Let $D$ be squarefree, $N=qD$, $v\mid D$ and $w\mid q$ be such that $(vw,\tfrac {N}{vw})=1$ and $(\tfrac qw,D)=1$. The singular part of $ \Psi_{\infty\frac{1}{vw}}^{(n)}(s)$ at $s=1$ is determined by 
    \begin{align*} (2s-1) \Psi_{\infty\frac{1}{vw}}^{(n)}(s) =&
 \, \frac{1}{\tilde q}\binom{n}{2}\left \langle  L^{(2)}\CT_{s=1}  D_{\infty;D}^{(n-2)}(z,s),  \frac{1}{\volD(s-1)}\right\rangle_D\\
& +\frac{1}{\tilde q}\left(\frac qw\right)^{1-s} \binom{n}{2} \left\langle L^{(2)}\Sing_{s=1} D_{\infty;D}^{(n-2)}(z,s),  E_{\frac{1}{v},0;D}(z,\bar s)\right\rangle_D\\
& +\frac{1}{\tilde q}\left(\frac qw\right)^{1-s} \binom{n}{1}\left\langle L^{(1)}\Sing_{s=1} D_{\infty;D}^{(n-1)}(z,s),  E_{\frac{1}{v},0;D}(z,\bar s)\right\rangle_D \! +O(1). 
\end{align*}
\end{prop}
\begin{proof}
    By Definition \ref{def psi} we have that   
\begin{align*} 
(2&s-1)\Psi_{\infty\frac{1}{vw}}^{(n)}(s) \\=& \binom{n}{1}\left\langle L^{(1)}D_{\infty;N}^{(n-1)}(z,s),  E_{\frac{1}{vw},0;N}(z,\bar s)\right \rangle_N+\binom{n}{2}\left\langle L^{(2)}D_{\infty;N}^{(n-2)}(z,s),  E_{\frac{1}{vw},0;N}(z,\bar s)\right \rangle_N\! . \end{align*}
We begin by analysing the first inner product. 
By the self-adjointness of the operator $L^{(1)}$ we may move it to the right hand side of the inner product. 
Since the residue of $E_{\frac{1}{vw},0;N}(z,\bar s)$ is constant, it is annihilated by $L^{(1)}$. Therefore the new right hand side $L^{(1)}E_{\frac{1}{vw},0;N}(z,\bar s)$ is regular at $s=1$. Using Proposition \ref{prop sing part D^n independent of q} and Proposition \ref{prop E series against phi at ALcusp}, we deduce that the singular part of the first inner product is determined by
\begin{align*}
\Big\langle D_{\infty;N}^{(n-1)}(z,s),  L^{(1)}E_{\frac{1}{vw},0;N}(z,\bar s)\Big \rangle_N\! =\frac{1}{\tilde q}&\Big\langle \Sing_{s=1} D_{\infty;D}^{(n-1)}(z,s),  L^{(1)}E_{\frac{1}{vw},0;N}(z,\bar s)\Big \rangle_N\!\!+O(1) \\ 
=\frac{1}{\tilde q}\Big(\frac qw\Big)^{1-s}\! &\Big\langle L^{(1)}\Sing_{s=1} D_{\infty;D}^{(n-1)}(z,s),  E_{\frac{1}{v},0;D}(z,\bar s)\Big \rangle_D\!\!+O(1).
\end{align*}
Similarly, we obtain 
\[\Big\langle L^{(2)} \Sing_{s=1}  D_{\infty;N}^{(n-2)}(z,s),  E_{\frac{1}{vw},0;N}(z,\bar s)\Big\rangle_N\!\!\! =\frac{1}{\tilde q}\left(\frac qw\right)^{1-s}\!\!\Big\langle L^{(2)}\Sing_{s=1} D_{\infty;D}^{(n-2)}(z,s),  E_{\frac{1}{v},0;D}(z,\bar s)\Big \rangle_D\!.\]
The last contribution to the singular part of $(2s-1)\Psi_{\infty \frac 1{vw}}^{(n)}(s)$
is the combination of the residue of the Eisenstein series and the constant term of $D^{(n-2)}_{\infty;N}(z,s)$ in the second inner product, given by 
$$\left\langle L^{(2)}\CT_{s=1} D_{\infty;N}^{(n-2)}(z,s),  \frac{1}{\volN (s-1)}\right \rangle_N.$$
Here we write $D^{(n-2)}_{\infty;N}$ as a linear combination of $G^{(a,b)}_{\infty,0;N}$ and apply Corollary \ref{cor Gab inner product level change}, yielding 
$$\left\langle L^{(2)} \CT_{s=1}D_{\infty;N}^{(n-2)}(z,s),  \frac{1}{\volN (s-1)}\right \rangle_N=\frac{1}{\tilde q}\left\langle L^{(2)} \CT_{s=1} D_{\infty;D}^{(n-2)}(z,s),  \frac{1}{\volD (s-1)}\right \rangle_D.$$
This concludes the proof. 
\end{proof}

The following lemma is needed to obtain simpler expressions for the second coefficient in the singular expansion of $\Psi^{(n)}_{\mathfrak{ab}}(s)$ at $s=1$. It relies on the adjointness properties of $L^{(1)}$, $L^{(2)}$ and $R_0$.
\begin{lem}\label{lem reduction constant fourier coeff formula two cusps}
For $0\leq k\leq n-1$ we have 
    \begin{align*}
       (2s-1)\Psi^{(n)}_{\mathfrak{ab}}(s)
         =& \binom {n}{k+1}\binom{k+1}{1}\langle  L^{(1)}D_{\mathfrak{a};N}^{(n-k-1)}(z,s),D_{\mathfrak{b};N}^{(k)}(z,\bar s)\rangle_N \\ &\qquad\qquad+\binom {n}{k+2}\binom{k+2}{2}\langle L^{(2)}D_{\mathfrak{a};N}^{(n-k-2)}(z,s),D_{\mathfrak{b};N}^{(k)}(z,\bar s)\rangle_N\\ &\qquad\qquad+\binom{n}{k+1}\binom{k+1}{2}\langle L^{(2)}D_{\mathfrak{a};N}^{(n-k-1)}(z,s), D_{\mathfrak{b};N}^{(k-1)}(z,\bar s)\rangle_N.
    \end{align*}
\end{lem}
\begin{proof}
In the following, all inner products are with respect to the group $\Gamma_0(N)$. 
For better readability we suppress $(z,s)$ from the notation: all terms on the left hand side of an inner product have $(z, s)$ as variables and on the right hand side $(z,\bar s)$.

We show the statement by induction. The claim for $k=0$ follows from the definition of $\Psi_\mathfrak{ab}^{(n)}(s)$ upon noting that $D^{(0)}_{\mathfrak{b};N}(z,s)=E_{\mathfrak{b},0;N}(z,s)$.

Assume the claim for $k-1$. We make use of the fact that $L^{(1)}$ and $L^{(2)}$ are self-adjoint and that for the resolvent a similar relation holds by Lemma \ref{lem resolvent self adjoint}. Additionally we use the recursive relation in Lemma \ref{lem PetRis recursive relation D} to decompose and recompose $D_{\mathfrak{a};N}^{(j)}(z,s)$ for suitable $j$ on both sides of the inner product and the identities 
$$\binom nk\binom{n-k}1=\binom{k+1}{1}\binom {n}{k+1}\text{  and  }\binom nk\binom{n-k}2=\binom{k+2}{2}\binom {n}{k+2}$$
to obtain
\begin{align*}
   &\left\langle \binom{n}{k}L^{(1)}D_{\mathfrak{a};N}^{(n-k)},\binom{k}{1}D_{\mathfrak{b};N}^{(k-1)}\right\rangle +\left\langle \binom{n}{k}L^{(2)}D_{\mathfrak{a};N}^{(n-k)},\binom{k}{2}D_{\mathfrak{b};N}^{(k-2)}\right\rangle \\
     &=\left\langle \binom{n}{k}D_{\mathfrak{a};N}^{(n-k)},\binom{k}{1}L^{(1)}D_{\mathfrak{b};N}^{(k-1)}\right\rangle +\left\langle \binom{n}{k}D_{\mathfrak{a};N}^{(n-k)},\binom{k}{2}L^{(2)}D_{\mathfrak{b};N}^{(k-2)}\right\rangle \\
&= \left\langle \binom{n}{k}R_0(s)\left(\binom{n-k}{1}L^{(1)}D_{\mathfrak{a};N}^{(n-k-1)}+\binom{n-k}{2}L^{(2)}D_{\mathfrak{a};N}^{(n-k-2)}\right),\right.\\&\qquad\qquad\qquad\qquad\qquad\qquad\qquad\qquad\qquad\qquad\quad\left.\binom{k}{1}L^{(1)} D_{\mathfrak{b};N}^{(k-1)}+\binom{k}{2}L^{(2)} D_{\mathfrak{b};N}^{(k-2)}\right\rangle \\
&= \left\langle \binom{k+1}{1}\binom {n}{k+1}L^{(1)}D_{\mathfrak{a};N}^{(n-k-1)}+\binom{k+2}{2}\binom {n}{k+2}L^{(2)}D_{\mathfrak{a};N}^{(n-k-2)},\right.\\&\qquad\qquad\qquad\qquad\qquad\qquad\qquad\qquad\quad\left.R_0(\bar s)\left(\binom{k}{1}L^{(1)} D_{\mathfrak{b};N}^{(k-1)}+\binom{k}{2}L^{(2)} D_{\mathfrak{b};N}^{(k-2)}\right)\right\rangle  \\
    &= \left\langle \binom {n}{k+1}L^{(1)}D_{\mathfrak{a};N}^{(n-k-1)},\binom{k+1}{1} D_{\mathfrak{b};N}^{(k)}\right\rangle +\left\langle\binom {n}{k+2}L^{(2)}D_{\mathfrak{a};N}^{(n-k-2)},\binom{k+2}{2} D_{\mathfrak{b};N}^{(k)}\right\rangle.
\end{align*}
It follows that
\begin{align*}
    & \binom{n}{k}\binom{k}{1}\left\langle L^{(1)}D_{\mathfrak{a};N}^{(n-k)},D_{\mathfrak{b};N}^{(k-1)}\right\rangle +\binom{n}{k+1}\binom{k+1}{2}\left\langle L^{(2)}D_{\mathfrak{a};N}^{(n-k-1)},D_{\mathfrak{b};N}^{(k-1)}\right\rangle\\ &\qquad\qquad+\binom{n}{k}\binom{k}{2}\left\langle L^{(2)}D_{\mathfrak{a};N}^{(n-k)},D_{\mathfrak{b};N}^{(k-2)}\right\rangle \\
    =& \binom {n}{k+1}\binom{k+1}{1}\left\langle  L^{(1)}D_{\mathfrak{a};N}^{(n-k-1)},D_{\mathfrak{b};N}^{(k)}\right\rangle +\binom {n}{k+2}\binom{k+2}{2}\left\langle L^{(2)}D_{\mathfrak{a};N}^{(n-k-2)},D_{\mathfrak{b};N}^{(k)}\right\rangle\\ &\qquad\qquad+\binom{n}{k+1}\binom{k+1}{2}\left\langle L^{(2)}D_{\mathfrak{a};N}^{(n-k-1)}, D_{\mathfrak{b};N}^{(k-1)}\right\rangle.
\end{align*}
This shows the claim. 
\end{proof}

\begin{thm}\label{thm pole order of psi_ab}
 The pole of $\Psi^{(n)}_\mathfrak{ab}(s)$ at $s=1$ is of order 
\begin{align*}
\begin{cases}
    \frac{n}{2}+1 &\text{ if $n$ is even,}\\
 \text{ at most }\lfloor\frac{n}{2}\rfloor &\text{ if $n$ is odd.}\\
  \end{cases}
\end{align*}
For $n$ odd and $\mathfrak{a}=\mathfrak{b}$ we have $\Psi^{(n)}_\mathfrak{ab}(s)=0$.

For $n$ even, $D$ squarefree, $f\in S_2(\GammaD)$ a newform, $N=qD$, $\mathfrak{a}=\frac{1}{vw}$ and $\mathfrak{b}=\frac{1}{v'w'}$ with $v,v'|D$ and $w,w'|q$ such that $(vw,\tfrac {N}{vw})=(v'w',\tfrac {N}{v'w'})=1$ and $(\tfrac qw,D)=(\tfrac q{w'},D)=1$, the first two coefficients in the singular expansion 
$$\Psi_{\frac{1}{vw}\frac{1}{v'w'}}^{(n)}(s)=a_n (s-1)^{-(\frac n2+1)}+a_n'(s-1)^{-\frac n2}+O\big((s-1)^{-(\frac n2-1)}\big)$$
are given by 
\begin{align*}
        &a_n=\frac{(-1)^{n/2}(2\pi)^{n}n!}{\tilde q} \frac{\|f\|_D^n }{\volD^{n/2+1}} \\
  &a_n'= \frac{(-1)^{n/2}(2\pi)^{n}n!}{\tilde q}  \left( \frac{-\|f\|_D^{n}\left(\log\left(\frac {q^2}{ww'}\right)+\frac{n}{2}+1\right)}{\volD^{\frac n2+1}}\right. \\
 & \qquad\qquad\qquad\qquad\qquad\qquad \left.  +\frac{2\|f\|_D^{n-2}\langle \tilde f\bar{\tilde f}c_D'(z),1\rangle_D +(\frac n2-1)\|f\|_D^{n-4}\langle R_0^{\reg}\tilde f\bar{\tilde f},\tilde f\bar{\tilde f}\rangle_D}{\volD^\frac n2}\right).
\end{align*}
    Here $c_D'(z)$ is the second coefficient in the singular expansion of $E_{\infty,0;D}(z,s)$ at $s=1$ and $R_0^{\reg}$ denotes the spectral expansion of the resolvent without the constant projection. 
\end{thm}

\begin{proof}
We first consider the case $n$ odd. We choose $k$ in Lemma \ref{lem reduction constant fourier coeff formula two cusps} to be $\lfloor \frac{n}{2}\rfloor$ and obtain 
 \begin{align}
       (2s-1)&\Psi^{(n)}_\mathfrak{ab}(s)= \frac{n!}{(\lfloor \frac{n}{2}\rfloor!)^2}\left\langle L^{(1)}D_{\mathfrak{a};N}^{(\lfloor \frac n2\rfloor)},D_{\mathfrak{b};N}^{(\lfloor \frac n2\rfloor)}\right\rangle  \label{eq expression psi_ab for n odd}\\
        &+\frac{n!}{(\lfloor \frac{n}{2}\rfloor-1)!\lfloor\frac n2\rfloor !2!}\left(\left\langle L^{(2)}D_{\mathfrak{a};N}^{(\lfloor \frac n2\rfloor-1)},D_{\mathfrak{b};N}^{(\lfloor \frac n2\rfloor)}\right\rangle +\left\langle L^{(2)}D_{\mathfrak{a};N}^{(\lfloor \frac n2\rfloor)},D_{\mathfrak{b};N}^{(\lfloor \frac n2\rfloor-1)}\right\rangle\right). \nonumber
    \end{align}
We first consider the case $\mathfrak{a}\neq \mathfrak{b}$. By Corollary \ref{cor pole order and leading coeff D^n}, we know that $D_{\mathfrak{c};N}^{(n)}(z,s)$ has a pole of order $\frac n2+1$ for $n$ even and of order at most $\frac{n-1}{2}$ if $n$ is odd.  
Since either $\lfloor \frac n2\rfloor$ or $\lfloor \frac n2\rfloor-1$ is even and the other one is odd, for the last two summands the respective order of the pole is at most $\lfloor \frac n2 \rfloor $.

For the first summand: If $\lfloor\frac{n}{2}\rfloor$ is even, the pole of $D_{\mathfrak{a};N}^{(\lfloor\frac n2\rfloor)}$ and $D_{\mathfrak{b};N}^{(\lfloor\frac n2\rfloor)}$ is each of order $\frac{\lfloor\frac n2\rfloor}{2}+1$ and the leading coefficient in the singular expansion is constant in $z$. Hence the leading coefficient of $D_{\mathfrak{a};N}^{(\lfloor\frac n2\rfloor)}$ is annihilated by $L^{(1)}$, a differentiation operator in $z$. Since $L^{(1)}$ is self-adjoint it also annihilates the leading coefficient of $D_{\mathfrak{b};N}^{(\lfloor\frac n2\rfloor)}$, yielding a total pole order of at most $\lfloor\frac n2\rfloor$, if $\lfloor\frac n2\rfloor$ is even.

For $n$ odd and $\lfloor\frac{n}{2}\rfloor$ odd, the first summand has a pole of order at most $2\left(\frac{\lfloor\frac{n}{2}\rfloor-1}{2}\right)=\lfloor \frac n2\rfloor -1$.

Next, we consider the case $n$ odd and $\mathfrak{a}=\mathfrak{b}$. By \eqref{eq D^n complex conjugation}, we have $\overline{D_{\mathfrak{a};N}^{(n)}(z,\bar s)}=(-1)^nD_{\mathfrak{a};N}^{(n)}(z,s)$. Therefore the last two summands in \eqref{eq expression psi_ab for n odd} cancel each other. 

It is left to analyse \begin{align}
&\left\langle D_{\mathfrak{a};N}^{(\lfloor \frac n2\rfloor)}(z,s),L^{(1)}D_{\mathfrak{a};N}^{(\lfloor \frac n2 \rfloor)}(z,\bar s)\right\rangle \nonumber \\
&\qquad \qquad =-2\pi\left\langle \bar {\tilde f}K_0 D_{\mathfrak{a};N}^{(\lfloor \frac n2\rfloor)}(z,s),D_{\mathfrak{a};N}^{(\lfloor \frac n2\rfloor)}(z,\bar s)\right\rangle-2\pi\left\langle \tilde fL_0 D_{\mathfrak{a};N}^{(\lfloor \frac n2\rfloor)}(z,s),D_{\mathfrak{a};N}^{(\lfloor \frac n2\rfloor)}(z,\bar s)\right\rangle. \label{eq in computation of pole order of psi}
\end{align}
Using the properties of the raising and lowering operator from Section \ref{s resovenvt and laplace op} and again \eqref{eq D^n complex conjugation}, for the second summand we have that 
\begin{align*}
    \left\langle \tilde fL_0 D_{\mathfrak{a};N}^{(k)}(z,s),D_{\mathfrak{a};N}^{(k)}(z,\bar s)\right\rangle&= -\left\langle \overline{\bar{\tilde f}K_0} D_{\mathfrak{a};N}^{(k)}(z,s), D_{\mathfrak{a};N}^{(k)}(z,\bar s)\right\rangle \\
  &=(-1)^{2k+1}\left\langle \overline{\bar{\tilde f}K_0 D_{\mathfrak{a};N}^{(k)}(z,\bar s)}, \overline{D_{\mathfrak{a};N}^{(k)}(z,s)}\right\rangle \\
   &=-\left\langle D_{\mathfrak{a};N}^{(k)}(z,s),\bar{\tilde f}K_0 D_{\mathfrak{a};N}^{(k)}(z,\bar s)\right\rangle \\
   &=- \left\langle  D_{\mathfrak{a};N}^{(k)}(z,s),K_{-2} \bar{\tilde f} D_{\mathfrak{a};N}^{(k)}(z,\bar s)\right\rangle\\
   &= - \left\langle \tilde fL_0 D_{\mathfrak{a};N}^{(k)}(z,s),D_{\mathfrak{a};N}^{(k)}(z,\bar s)\right\rangle.
\end{align*}
Therefore the second summand in \eqref{eq in computation of pole order of psi} has to equal zero.
Note that this crucially uses the equality of $\mathfrak{a}$ and $\mathfrak{b}$. The first summand in \eqref{eq in computation of pole order of psi} is zero analogously.
Hence \eqref{eq expression psi_ab for n odd} for $\mathfrak{a}=\mathfrak{b}$ equals zero, finishing the proof of the claim for $n$ odd.

For $n$ even we choose $k$ in Lemma \ref{lem reduction constant fourier coeff formula two cusps} to be $\frac{n}{2}$, yielding
\begin{align*}
       (2s-1)\Psi^{(n)}_{\mathfrak{ab}}(s)
         =& \binom {n}{\frac{n}{2}+1}\binom{\frac{n}{2}+1}{1}\left\langle  L^{(1)}D_{\mathfrak{a};N}^{(\frac{n}{2}-1)}(z,s),D_{\mathfrak{b};N}^{(\frac{n}{2})}(z,\bar s)\right\rangle_N \\ &\qquad\qquad+\binom {n}{\frac{n}{2}+2}\binom{\frac{n}{2}+2}{2}\left\langle L^{(2)}D_{\mathfrak{a};N}^{(\frac{n}{2}-2)}(z,s),D_{\mathfrak{b};N}^{(\frac{n}{2})}(z,\bar s)\right\rangle_N\\ &\qquad\qquad+\binom{n}{\frac{n}{2}+1}\binom{\frac{n}{2}+1}{2}\left\langle L^{(2)}D_{\mathfrak{a};N}^{(\frac{n}{2}-1)}(z,s), D_{\mathfrak{b};N}^{(\frac{n}{2}-1)}(z,\bar s)\right\rangle_N.
    \end{align*}
We again use Corollary \ref{cor pole order and leading coeff D^n}.
The pole order of $\left\langle L^{(1)}D_{\mathfrak{a};N}^{(\frac n2-1)},D_{\mathfrak{b};N}^{(\frac n2)}\right\rangle$ is at most $\frac n2-1$: Assume for instance that $\frac{n}{2}$ is even. Then its leading coefficient is constant and hence annihilated by $L^{(1)}$.  
Thus for $n$ even, the pole of highest order $\frac{n}{2}+1$ comes from 
\begin{align}\label{eq highest pole in even case}
&\left\langle L^{(2)} D_{\mathfrak{a};N}^{(\frac n2 -2)}(z,s),D_{\mathfrak{b};N}^{(\frac n2)}(z,\bar s)\right\rangle_N  &\text{ for $\frac{n}{2}$ even}\\ 
&\left\langle L^{(2)}D_{\mathfrak{a};N}^{(\frac n2-1)}(z,s),D_{\mathfrak{b};N}^{(\frac n2 -1)}(z,\bar s)\right\rangle_N &\text{ for $\frac{n}{2}$ odd}.\label{eq highest pole in even case 2}
\end{align}
The respective other term has a pole of order at most $\frac{n}{2}-1$, implying that the leading two coefficients are given by \eqref{eq highest pole in even case} or \eqref{eq highest pole in even case 2} and equal
    \begin{align*}
    \text{for}&\ \frac{n}{2}\text{ even}\\
        a_n&=-8\pi^2\binom{n}{\frac n2\!+\!2}\binom{\frac{n}{2}\!+\!2}{2} \frac{\|f\|_D^2C_{\frac n2-2,\mathfrak{a}}C_{\frac n2,\mathfrak{b}}}{\tilde q},\\
a_n'&=-2a_n-8\pi^2\binom{n}{\frac n2\!+\!2}\binom{\frac{n}{2}\!+\!2}{2} \frac{\left(C_{\frac n2-2,\mathfrak{a}}\left\langle \tilde f\bar{\tilde f},C'_{\frac n2,\mathfrak{b}}(z)\right\rangle_D \!+C_{\frac n2,\mathfrak{b}}\left\langle \tilde f\bar{\tilde f},C'_{\frac n2-2,\mathfrak{a}}(z)\right\rangle_D \right)}{\tilde q},\\
\text{for}&\ \frac{n}{2}\text{ odd}\\
        a_n&=-8\pi^2\binom{n}{\frac n2\!+\!1}\binom{\frac n2\!+\!1}{2} \frac{\|f\|_D^2C_{\frac n2-1,\mathfrak{a}}C_{\frac n2-1,\mathfrak{b}}}{\tilde q},\\
a_n'&=-2a_n\!-8\pi^2\binom{n}{\frac n2\!+\!1}\binom{\frac n2\!+\!1}{2} \frac{\left(C_{\frac n2-1,\mathfrak{a}}\left\langle \tilde f\bar{\tilde f},C'_{\frac n2-1,\mathfrak{b}}(z)\right\rangle_D \!\!\!+\!C_{\frac n2-1,\mathfrak{b}}\left\langle \tilde f\bar{\tilde f},C'_{\frac n2-1,\mathfrak{a}}(z)\right\rangle_D \right)}{\tilde q},
    \end{align*}
where $C_{n,\mathfrak{a}}$ and $C'_{n,\mathfrak{a}}(z)$ are the coefficients from Corollary \ref{cor pole order and leading coeff D^n}. The coefficients are real and we may therefore place them on either side of the inner product. One of these coefficients absorbs the $\tilde q$ appearing from the level change of the inner product. Note that $-2$ is the derivative of $\frac{1}{2s-1}$ at $s=1$. Together with explicit computations for $n=2$ and $4$ using Corollary \ref{cor inner product ff e at general cusp with atkin lehner thy}, this yields the claimed coefficients. 
\end{proof}

\subsection*{Consequences for the generating series}

Next we introduce the explicit formula for the constant Fourier coefficient of the Eisenstein series $E_\mathfrak{a}^{(n)}(\sigma_\mathfrak{b}z,s)$. Petridis and Risager obtain this formula by first using the functional equation analogue for the resolvent stated in Theorem \ref{thm resolvent limiting absorption principle} to obtain a functional equation for $D_{\mathfrak{a};N}^{(n)}(z,s)$ with explicit coefficients (see \cite{PetRis}, Thm. 5.2). From this they deduce a functional equation for $E_\mathfrak{a}^{(n)}(z,s)$, again with explicit coefficients (\cite{PetRis}, Thm. 5.4). This yields the following. 
\begin{lem}\label{lem formula for constant fourier coeff petris two cusps}
    For the twisted Eisenstein series $E_\mathfrak{a}^{(n)}(\sigma_\mathfrak{b}z,s)$, the constant Fourier coefficient is given by 
    \begin{align*}
  \pi^{1/2} \frac{\Gamma(s-1/2)} {\Gamma(s)}   L_{\mathfrak{ab}}^{(n)}(s)&=\sum_{k=0}^n\binom{n}{k}\Psi_{\mathfrak{ab}}^{(k)}(s)\left(-2\pi i \int_{\mathfrak{a}}^\mathfrak{b}\Re(f(z)\, \dd z)\right)^{n-k}.
    \end{align*}
\end{lem}

\begin{proof}
    See \cite{PetRis}, (6.1) combined with (5.4). The sign agrees with our normalization, since it is flipped from \cite{PetRis} in Lemma \ref{lem PetRis recursive relation D} and Theorem \ref{thm resolvent limiting absorption principle}, both used in the proof of this formula. 
\end{proof}

\begin{rem}
    This gives a simpler proof of Theorem \ref{thm pole order of psi_ab} in the case $n$ odd and $\mathfrak{a}=\mathfrak{b}$: the vanishing of $\Psi_{\mathfrak{aa}}^{(n)}(s)$ now follows immediately from \eqref{eq M^n relation with itself}.
\end{rem}

\begin{lem}\label{lem relation M^n with psi}
For $\Re(s)>1$ we have
$$M_u^{(n)}(s)=\left(\frac{N}{u}\right)^s\frac{\Gamma(s)}{\pi^{1/2}\Gamma(s-1/2)}  \Psi_{\infty \frac 1u}^{(n)}(s).$$
 The same holds for $\Re(s)>\frac12$ as an equation of meromorphic functions.  
\end{lem}

\begin{proof}  
We denote $\alpha=\Re(f(z)\, \dd z)$.
By Lemma \ref{lem realtion L_ab to arithmetic progressions} we have 
$$M_u^{(n)}(s)=\left(\frac{N}{u}\right)^s\sum_{k=0}^n \binom nk \left(2\pi i \int_{i\infty}^{\frac{1}{u}}\alpha \right)^{n-k}L_{\infty\frac{1}{u}}^{(k)}(s).$$
Together with Lemma \ref{lem formula for constant fourier coeff petris two cusps} and the identity
$$\binom{n}{k}\binom{k}{j}=\binom{n}{j}\binom{n-j}{k-j}$$
the sum in the above expression equals up to Gamma factors
\begin{align*}
    &\sum_{k=0}^n  \sum_{j=0}^k  \binom nk \binom{k}{j} \Psi_{\infty\frac{1}{u}}^{(j)}(s) \left(2\pi i \int_{i\infty}^{\frac{1}{u}}\alpha \right)^{n-j}(-1)^{k-j}\\
    =&\sum_{j=0}^n \binom nj \Psi_{\infty\frac{1}{u}}^{(j)}(s) \left(2\pi i \int_{i\infty}^{\frac{1}{u}}\alpha \right)^{n-j}\sum_{k=j}^n \binom{n-j}{k-j}(-1)^{k-j}\\
    =&\sum_{j=0}^n \binom nj \Psi_{\infty\frac{1}{u}}^{(j)}(s) \left(2\pi i \int_{i\infty}^{\frac{1}{u}}\alpha \right)^{n-j}\sum_{k=0}^{n-j} \binom{n-j}{k}(-1)^{k}\\
=&\Psi_{\infty\frac{1}{u}}^{(n)}(s), 
\end{align*}
which proves the claim.
\end{proof}

This allows us to transfer the results that we obtained for $\Psi_{\infty\frac1u}^{(n)}(s)$ to $M_u^{(n)}(s)$.
\begin{prop}\label{prop bound M_u on vertical lines}
     Let $n$ be fixed and $s=\sigma+it$. For $1/2+\varepsilon\leq \sigma \leq 2$ and  $\dist(s(1-s),\spec \Delta_0)>\varepsilon$, we have the bound 
$$M_u^{(n)}(s) \ll_{n,\varepsilon} \left(\frac{N}{u}\right)^{\sigma}(1+|t|)^{1/2}.$$
Here the implied constant is independent of $N$ and $u$.
\end{prop}

\begin{proof}
Combining Lemma \ref{lem relation M^n with psi} with the bound from Lemma \ref{lem bounds for psi} 
$$\Psi_{\infty \frac 1u}^{(n)}(s)\ll_{n,\varepsilon} 1$$
and Stirling's formula for the quotient of Gamma factors 
$$\frac{\Gamma(s)}{\Gamma(s-1/2)}\ll (1+|t|)^{1/2},$$
we obtain the desired result. 
\end{proof}

\begin{thm}\label{thm pole order of M_ab^n} 
Let $D$ be squarefree, $f\in S_2(\GammaD)$ be a newform, $N=qD$ and $v|D$, $w|q$ such that $(vw,\tfrac {N}{vw})=1$ and $(\tfrac qw,D)=1$. 

\begin{enumerate}[(i)]
    \item 
The series $M_{vw}^{(n)}(s)$ has a pole at $s=1$ of order $\frac{n}{2}+1$ if $n$ is even and of order at most $\lfloor \frac n2\rfloor$ if $n$ is odd. For $vw=N$ and $n$ odd we have $M_{vw}^{(n)}(s)=0$.
\item For $n$ even, the first two coefficients in the singular expansion are given by 
\begin{align*}
        &b_n=\frac{N}{vw}\frac{(-1)^{n/2}2(2\pi)^{n-1}n!}{q\prod_{\substack{p|q\\p\nmid D}}(1+\frac1p)} \frac{\|f\|_D^n }{\volD^{n/2+1}}, \\
  &b_n'= \frac{N}{vw} \frac{(-1)^{n/2}2(2\pi)^{n-1}n!}{q\prod_{\substack{p|q\\p\nmid D}}(1+\frac1p)}  \left( \frac{\|f\|_D^{n}\left(\log\left(\frac{4D}{v}\right)-\frac n2-1\right)}{\volD^{\frac n2+1}}\right. \\
 &\qquad \qquad\qquad\qquad \left.  +\frac{2\|f\|_D^{n-2}\langle \tilde f\bar{\tilde f}c_D'(z),1\rangle_D +(\frac n2-1)\|f\|_D^{n-4}\langle R_0^{\reg}\tilde f\bar{\tilde f},\tilde f\bar{\tilde f}\rangle_D}{\volD^\frac n2}\right),
\end{align*}
    where $c_D'(z)$ is the second coefficient in the singular expansion of $E_{\infty,0;D}(z,s)$ at $s=1$ and $R_0^{\reg}$ denotes the spectral expansion of the resolvent without the constant projection. 
\item Every coefficient in the singular part of $M_{vw}^{(n)}(s)$ at $s=1$ is of the form $$\frac{C}{w\prod_{\substack{p\mid q\\p\nmid D}}(1+\frac1p)},$$ where each $C$ is independent of $q$ and $w$. 
    \end{enumerate}
\end{thm}
\begin{proof}
     The claims $(i)$ and $(ii)$ follow from Theorem \ref{thm pole order of psi_ab}, Lemma \ref{lem relation M^n with psi} and the computation of the derivative 
     $$ \left( \left(\frac{N}{vw}\right)^s \frac{\Gamma(s)}{\pi^{1/2}\Gamma(s-1/2)}\right)'\Biggm|_{s=1}
     =\frac{N}{vw\pi}\log\left(\frac{4N}{vw}\right).$$
  This is straightforward using  
\begin{equation}\label{eq derivative gamma factor}    
\left(\frac{\Gamma(s)}{\Gamma(s-1/2)}\right)'=\left(\frac{\Gamma'(s)}{\Gamma(s)}-\frac{\Gamma'(s-1/2)}{\Gamma(s-1/2)}\right)\frac{\Gamma(s)}{\Gamma(s-1/2)}\end{equation}
and the fact that $\frac{\Gamma'}{\Gamma}$ equals $-\gamma$ at $s=1$ and $-2\log 2-\gamma$ at $s=1/2$.
The logarithm depending on $q$ then simplifies, because  
$$\log\left(\frac{4N}{vw}\right)-\log\left(\frac {q}{w}\right)=\log\left(\frac{4D}{v}\right).$$

To show claim $(iii)$ we combine Proposition \ref{prop psi all coeffs} and Lemma \ref{lem relation M^n with psi}, yielding  
\begin{align*}
\frac{\pi^{1/2}\Gamma(s-1/2)}{\Gamma(s)}(2s&-1)M_{vw}^{(n)}(s)=\left(\frac{Dq}{vw}\right)^s\frac{1}{\tilde q}\binom{n}{2}\!\left \langle \! L^{(2)}\CT_{s=1}  D_{\infty;D}^{(n-2)}(z,s),  \frac{1}{\volD(s-1)}\right\rangle_D\\
& +\left(\frac{D}{v}\right)^s\frac{1}{\tilde q}\frac qw \binom{n}{2} \left\langle L^{(2)}\Sing_{s=1} D_{\infty;D}^{(n-2)}(z,s),  E_{\frac{1}{v},0;D}(z,\bar s)\right\rangle_D\\
& +\left(\frac{D}{v}\right)^s\frac{1}{\tilde q}\frac qw \binom{n}{1}\left\langle L^{(1)}\Sing_{s=1} D_{\infty;D}^{(n-1)}(z,s),  E_{\frac{1}{v},0;D}(z,\bar s)\right\rangle_D \! +O(1). 
\end{align*}
The first summand on the right hand side has a pole of order one at $s=1$ with residue 
$$\frac{D}{v}\frac{1}{\tilde q}\frac{q}{w}\binom{n}{2}\!\left \langle \! L^{(2)}\CT_{s=1}  D_{\infty;D}^{(n-2)}(z,s),  \frac{1}{\volD}\right\rangle_D.$$
Then $(iii)$ follows upon noting that 
$$\frac{1}{\tilde q}\frac q w= \frac{1}{w\prod_{\substack {p\mid q \\ p\nmid D}}(1+\frac 1p)}.$$
\end{proof}

\subsection*{The fourth moment}\label{s singular part for small moments}

Lastly we compute the full singular part of $M_N^{(4)}(s)$ for the fourth moment. For the first and second moment this has already been achieved in \cite{PetRis}. Since taking $c\equiv 0\mods N$ corresponds to fixing $\mathfrak{a}=\mathfrak{b}=\infty$, in this section we omit the cusp from the notation and write $D_N^{(n)}(z,s)$ for $D_{\infty;N}^{(n)}(z,s)$.

\begin{thm}\label{thm singular part fourth mom}
   Let $D$ be squarefree and $f\in S_2(\Gamma_0(D))$ be a newform. At $s=1$ the Dirichlet series $M_{N}^{(4)}(s)$ has a pole of order three. Its full singular part is given by 
    $$M_{N}^{(4)}(s)=\frac{1}{q\prod_{\substack{p|q\\p\nmid D}}(1+\frac1p)}\left(d_{-3}(s-1)^{-3}+d_{-2}(s-1)^{-2}+d_{-1}(s-1)^{-1}\right)+O(1).$$
The coefficients $d_{-3}$ and $d_{-2}$ correspond to $q\prod_{\substack{p|q\\p\nmid D}}(1+\tfrac 1p)b_4$ and $q\prod_{\substack{p|q\\p\nmid D}}(1+\tfrac 1p)b_4'$ in Theorem \ref{thm pole order of M_ab^n}. The residue equals
\begin{align*}
    d_{-1}&=q\prod_{\substack{p|q\\p\nmid D}}(1+\tfrac 1p)\left(a_4\left(\frac{2(\log2)^2}{\pi}-\frac{1}{6}\pi\right) +a'_4\frac{2\log 2}{\pi}+a''_4\frac{1}{\pi}\right),
\end{align*}
with $a_4$ and $a_4'$ as in Theorem \ref{thm pole order of psi_ab} and
\begin{align*}
    &a''_4=-2a'_4\!+\!\frac{3\cdot 2^7\pi^4 }{q\prod\limits_{\substack{p|q\\p\nmid D}}(1+\frac1p)\volD}\Bigg(\frac{\|f\|^4_D}{\volD^2}\!+\!\frac{2\|f\|^2_D}{\volD}\left\langle \tilde f \bar{\tilde f},c_D''(z)-c_D'(z)\right\rangle_D  \!\!\!
    +\langle \tilde f\bar{\tilde f}c'_{D}(z),1\rangle_D^2
   \\ 
 &
   +\!\frac{\left \langle \partial_sR_0^{\reg}(\tilde f\bar{\tilde f}),\tilde f\bar{\tilde f}\right\rangle_D}{\volD}
  \!+]! 2\left\langle \tilde f \bar{\tilde f} R_0^{\reg}(\tilde f \bar{\tilde f}),c_D'(z)\right\rangle_D 
\!\!-\!\left\langle 4\Im( \tilde fL_0R^{\reg}_0\tilde f\bar{\tilde f}), R_0(\Im(\tilde fL_0c'_D(z)))\right\rangle_D \\
& -\left\langle 2\Re(R_0\tilde fL_0R_0\tilde fL_0 c_D'(z)),\tilde f \bar{\tilde f}\right\rangle_D
-\left\langle 2\Re(R_0\tilde fL_0R_0\bar{\tilde f}K_0c_D'(z)),\tilde f \bar{\tilde f}\right\rangle_D \Bigg).
\end{align*}
Here $c_D'(z)$ and $c_D''(z)$ denote the coefficients in the Laurent series of $E_{\infty,0;D}(z,s)$ as defined in Proposition \ref{prop laurent expansion standard eisenstein series level N} and $R_0^{\reg}$ denotes the spectral expansion of the resolvent without the constant projection. 
\end{thm}

\begin{proof} Recall that $\tilde q= q\prod_{\substack{p|q\\p\nmid D}}\big(1+\frac1p\big)$. After applying Theorem \ref{thm pole order of M_ab^n} it is left to compute the residue $d_{-1}$. By Lemma \ref{lem relation M^n with psi} we have 
$$M_N^{(4)}(s)=1^s\frac{\Gamma(s)}{\pi^{1/2}\Gamma(s-1/2)}\Psi_{\infty\infty}^{(4)}(s).$$
The Taylor expansion of the gamma quotient at $s=1$ is 
$$\frac{\Gamma(s)}{\pi^{1/2}\Gamma(s-1/2)}=\frac{1}{\pi}+\frac{2\log 2}{\pi}(s-1)+\frac{1}{2!}\left(\frac{2^2(\log2)^2}{\pi}-\frac{1}{3}\pi\right)(s-1)^2+O((s-1)^3).$$
This follows using \eqref{eq derivative gamma factor}
and the following values of the digamma and trigamma function $$\frac{\Gamma'}{\Gamma}(1)=-\gamma, \ \frac{\Gamma'}{\Gamma}(1/2)=-2\log 2-\gamma, \ \left(\frac{\Gamma'}{\Gamma}\right)'(1)=\frac{\pi^2}{6}\text{ and }\left(\frac{\Gamma'}{\Gamma}\right)'(1/2)=\frac{\pi^2}{2}.$$
This gives the shape of $d_{-1}$. It is left to compute $a''_4$. 

By Lemma \ref{lem reduction constant fourier coeff formula two cusps} for $k=1$ we obtain that $(2s-1)\Psi_{\infty\infty}^{(4)}(s)$ equals
\begin{align}\label{eq in fourth moment the three inner products}
     &12\langle L^{(1)}D_N^{(2)}(z,s),D_N^{(1)}(z,\bar s)\rangle_N \!+\!12\langle L^{(2)}D_N^{(1)}(z,s),D_N^{(1)}(z,\bar s)\rangle_N \!+\!6\langle  L^{(2)}D_N^{(2)}(z,s),E_{0;N}(z,\bar s) \rangle_N. 
\end{align}
We want to compute the residue of this expression and proceed by considering each summand separately.

We start with the first summand. By Corollary \ref{cor pole order and leading coeff D^n} we know that $D_N^{(1)}(z,s)$ is regular at $s=1$.
Using \eqref{eq D in terms of Gab0} and Lemma \ref{lem recurrence Gab with raising and lowering}, we expand 
\begin{align*}
    &D_N^{(1)}(z,\bar s)=-2\pi\left(R_0\tilde fL_0E_{0;N}(z,\bar s)+ R_0 \bar{\tilde f} K_0E_{0;N}(z,\bar s)\right).
    \end{align*}
Note that the raising or respectively lowering operator annihilates the residue coming from $E_{0;N}(z,\bar s)$, since it is constant in $z$.

By Corollary \ref{cor pole order and leading coeff D^n} we know that 
\begin{equation}   \label{eq in fourth mom 2}
  D_N^{(2)}(z,s)=\frac{C_2}{\tilde q}(s-1)^{-2}+\frac{C'_2(z)}{\tilde q}(s-1)^{-1}+C''_2(z)+O(s-1),\end{equation}
where $C_2$ and $C_{2}'(z)$ are independent of $q$.

Since $L^{(1)}$ annihilates $\frac{C_2}{\tilde q}(s-1)^{-2}$,  the residue of the first summand in \eqref{eq in fourth moment the three inner products} is 
\begin{align*}
    12\res_{s=1}\langle L^{(1)}&D_N^{(2)}(z,s),D_N^{(1)}(z,\bar s)\rangle_N =12\frac{1}{\tilde q} \langle L^{(1)}C_2'(z),D_N^{(1)}(z,1)\rangle_N\\
   &= -12\cdot2\pi\frac{1}{\tilde q} \langle L^{(1)}C_2'(z),R_0\tilde fL_0c'_N(z)+ R_0 \bar{\tilde f} K_0c'_N(z)\rangle_N.
\end{align*}
Using the adjointness properties of $R_0, K_0$ and $L_0$, we may move them to the left hand side in the inner product and apply Proposition \ref{prop E series inner product level change}. Therefore the above equals
\begin{align*}&\frac{-3\cdot2^3\pi }{\tilde q}\langle K_{-2} \bar{\tilde f} R_0 L^{(1)}C'_2(z)+L_{2} \tilde f R_0 L^{(1)}C'_2(z),c'_D(z)\rangle_D \\
&=\frac{-3\cdot2^3\pi }{\tilde q}\langle L^{(1)}C'_2(z),R_0(\tilde fL_0c'_D(z)+ \bar{\tilde f} K_0c'_D(z))\rangle_D \\
&=\frac{3\cdot2^4\pi^2 }{\tilde q}\langle \bar{\tilde f}K_0C'_2(z)+ \tilde fL_0C'_2(z),2i R_0(\Im(\tilde fL_0c'_D(z)))\rangle_D \\
&=\frac{3\cdot2^4\pi^2 }{\tilde q}\langle 2i\Im(\tilde fL_0C'_2(z)),2i R_0(\Im(\tilde fL_0c'_D(z)))\rangle_D \\
&=\frac{-3\cdot2^9\pi^4 }{\tilde q\volD}\langle \Im( \tilde fL_0(\langle\tilde f \bar{\tilde f}c_D'(z),1\rangle_D-\|f\|_D^2\volD^{-1}+R^{\reg}_0(\tilde f\bar{\tilde f})), R_0(\Im(\tilde fL_0c'_D(z)))\rangle_D \\
&=\frac{-3\cdot2^9\pi^4 }{\tilde q\volD}\langle \Im( \tilde fL_0R^{\reg}_0(\tilde f\bar{\tilde f})), R_0(\Im(\tilde fL_0c'_D(z)))\rangle_D, \\
\end{align*}
where we used \eqref{eq loweing operator is minus complex conjugate raising operator}, Corollary \ref{cor pole order and leading coeff D^n} and that $L_0$ annihilates the constant part of $C_2'(z)$.

The second summand in \eqref{eq in fourth moment the three inner products} is regular, since $D_N^{(1)}(z,s)$ is regular at $s=1$.

For the third summand, the residue is given by 
\begin{align}
\label{eq in fourth moment the residue of the third summand} 6\res_{s=1} \langle  L^{(2)}&D_N^{(2)}(z,s),E_{0;N}(z,\bar s)\rangle_N\\  
=&6\left\langle L^{(2)} \frac{C_2}{\tilde q},c_N''(z)\right\rangle_N+6\left\langle L^{(2)} \frac{C'_2(z)}{\tilde q},c_N'(z)\right\rangle_N+6\left\langle L^{(2)} C''_2(z),\frac{1}{\tilde q\volD}\right\rangle_N.\nonumber\end{align}

By Corollary \ref{cor pole order and leading coeff D^n} and Proposition \ref{prop third coefficient D2} we know the coefficients $C_2, C_2'(z)$ and $C''_2(z)$.
Since in each inner product at least one coefficient is constant or independent of $q$, similarly to the first summand we can drop the level to $D$. 

In total the residue of \eqref{eq in fourth moment the three inner products} equals 
\begin{align*}
 &\frac{3\cdot 2^7\pi^4 }{\tilde q\volD}\Bigg(\frac{\|f\|^4_D}{\volD^2}\!+\!\frac{2\|f\|^2_D}{\volD}\left\langle \tilde f \bar{\tilde f},c_D''(z)-c_D'(z)\right\rangle_D 
 \!\!\!+\! \left\langle \tilde f \bar{\tilde f} R_0^{\reg}(\tilde f \bar{\tilde f}),c_D'(z)\right\rangle_D 
 \!\!\!+\!\langle \tilde f\bar{\tilde f}c'_{D}(z),1\rangle_D^2
 \\
& \ 
 +\!\left\langle \tilde f \bar{\tilde f} R_0^{\reg}\big(\tilde f \bar{\tilde f}c_D'(z)\big),1\right\rangle_D  
\!\!\!+\!\frac{\left \langle \partial_sR_0^{\reg}(\tilde f\bar{\tilde f}),\tilde f\bar{\tilde f}\right\rangle_D}{\volD}
\!-\!\left\langle 4\Im( \tilde fL_0R^{\reg}_0(\tilde f\bar{\tilde f})), R_0(\Im(\tilde fL_0c'_D(z)))\right\rangle_D \\
&\  -\left\langle 2\Re(R_0\tilde fL_0R_0\tilde fL_0 c_D'(z)),\tilde f \bar{\tilde f}\right\rangle_D
-\left\langle 2\Re(R_0\tilde fL_0R_0\bar{\tilde f}K_0c_D'(z)),\tilde f \bar{\tilde f}\right\rangle_D \Bigg).
\end{align*}
Note that by the adjointness properties of the resolvent and the fact that $c_D'(z)$ and $\tilde f\bar {\tilde f}$ are real-valued we have 
\[\left\langle \tilde f \bar{\tilde f} R_0^{\reg}(\tilde f \bar{\tilde f}),c_D'(z)\right\rangle_D =\left\langle \tilde f \bar{\tilde f} R_0^{\reg}\big(\tilde f \bar{\tilde f}c_D'(z)\big),1\right\rangle_D.\]
Lastly, since $a'_4$ is the second coefficient for $\Psi_{\infty\infty}^{(4)}$ and not $(2s-1)\Psi_{\infty\infty}^{(4)}$, we need to take the Taylor expansion of the factor $\frac{1}{(2s-1)}$ into account to obtain the claimed expression for $a''_4$. 
\end{proof}

\begin{rem}
For $u=vw\neq N$, the full singular part of $M^{(4)}_{vw}(s)$ can be computed analogously. Its coefficients are then expressed in terms of the Laurent coefficients of $E_{\frac1v,0;D}(z,s)$ at $s=1$.
\end{rem}

\section{Proof of the main theorems}\label{s small moments}

In this section we prove the main results stated in the introduction. Using the analytic properties of $M^{(n)}_{vw}(s)$ from Section \ref{s: M^n}, we first prove Theorem \ref{thm main general cusp}, which implies Theorem \ref{thm main 1 introdution mod symb}. We then use a sieve argument to deduce asymptotics for all moments with squarefree denominators. Finally, we compute the variance and conclude the normal distribution stated in Theorem \ref{thm main normal distribution on squarefree denominators}.

To pass from $M^{(n)}_{vw}(s)$ to the moments via Mellin inversion, we use a smooth cut-off function, whose Mellin transform satisfies the following standard bound.
\begin{lem}\label{Bound mellin trafo}
Let $\Delta \in(0,1]$. Consider a smooth cut off function $\varphi_\Delta(x)$, supported in $[0,1+\Delta]$ and equal to $1$ in $[0,1]$. Let $\widehat{\varphi_\Delta}(s)$ be its Mellin transform. Then for $\frac 12\leq \Re(s) \leq 3 $ and any $m\geq 1$ we have
\[\widehat{\varphi_\Delta}(s)\ll \frac{1}{\vert s +1\vert ^m}\Delta^{-m+1},\]
where the implied constant only depends on $\varphi$ and $m$.
\end{lem}

\begin{proof}
We know that the derivatives are bounded by 
\begin{equation}\label{bound derivative}
    \varphi_\Delta^{(m)}\ll \Delta^{-m}.
\end{equation}
For the Mellin transform we therefore obtain by integration by parts
\begin{align*}
\widehat{\varphi_\Delta}(s)&=\int_0^\infty \varphi_\Delta(x)\frac{x^s}{x}\, \dd x  \\
&=(-1)^m\frac{1}{s}\cdots \frac{1}{s+m-1}\int_0^\infty \varphi_\Delta^{(m)}(x)x^{s+m-1}\, \dd x\\
&\ll \frac{1}{\vert s+1\vert^m}\Delta^{-m+1}.
\end{align*}    
This shows the claim for $m\in \NN$ and implies that for all $K\in \NN$ we have
$$|\widehat{\varphi_\Delta}(s)|\ll \Delta\min_{\substack{1\leq m\leq K\\m\in \NN}}\frac{1}{(\Delta |s+1|)^m}.$$
This is a monotonic function, hence the minimum is at $m=K$ or $m=1$. Therefore we may allow $m\in\RR$.
\end{proof}

Using this bound, we apply the Mellin inversion formula together with a contour shift to prove a more general version implying Theorem \ref{thm main 1 introdution mod symb}.

\begin{thm}\label{thm main general cusp}
Let $D$ be squarefree, $f\in S_2(\GammaD)$ a fixed newform, $N=qD$, $v\mid D$ and $w\mid q$ be such that $(vw,\tfrac {N}{vw})=1$ and $(\tfrac qw,D)=1$. Let 
$\alpha=\frac{1}{3}(1-2\theta)-\varepsilon$, where $\varepsilon>0$ and $\theta$ is the uniform spectral gap of the Laplace operator on congruence subgroups. Then we have 
$$\sum_{\substack{c\leq X \\(c,N)=vw}}\sumst_{a\mods c} \langle a/c \rangle^n=\frac{ P_{n,v}(\log(X))X^2}{w\prod_{\substack{p|q\\p\nmid D}}(1+\frac1p)} +O_{f,n,\varepsilon}\left(\left(\frac{N}{vw}\right)^{1-\alpha}X^{2-2\alpha}\log(X)^n\right),$$
where $P_{n,v}(x)$ is a polynomial, whose coefficients depend on $f$, its level $D$, and $v$. The implied constant in the error term is independent of $vw$ and $N$.
\begin{itemize}
    \item For $n$ even, $P_{n,v}(x)\in \RR[x]$ is of degree $\frac{n}{2}$ and the leading coefficient equals 
    $$ \frac{D}{v}\frac{1}{\pi \volD}  \frac{n!}{(n/2)!2^{n/2}} \left( -\frac{16\pi^2 \|f\|_D^2 }{\volD}\right)^{n/2}.$$
    \item For $n$ odd, the degree of $P_{n,v}(x)\in i\RR[x]$ is bounded by  $\lfloor\frac n2\rfloor-1$. If $vw=N$ we have $P_{n,v}(x)\equiv 0$, yielding 
    $$\sum_{\substack{c\leq X \\c\equiv 0\mods N}}\sumst_{a\mods c} \langle a/c \rangle^{n}\ll X^{2-2\alpha}\log(X)^n.$$
\end{itemize}
\end{thm}

\begin{proof}
Write $u=vw$. We set $\Delta=\left(\sqrt{\frac{N}{u}}X\right)^{-\beta}$.
We want to compute 
$$\sum_{\substack{c\leq X \\ (c,N)=u }} \sumst_{\substack{a\mods c }} \langle a/c \rangle^n=\sum_{\substack{ (c,N)=u}} \sumst_{\substack{a\mods c }} \langle a/c \rangle^n \varphi_\Delta\left(\frac{c}{X}\right)+ O(\Delta X^2 \log (X)^n).$$
The error term comes from the remainder when doing the smooth cut off: the remaining $c$-sum is of length $\Delta X$, the $a$-sum of length $c\sim X$ and for $\langle a/c\rangle$ we use the bound $\langle a/c \rangle \ll \log(c)\sim \log(X)$ from Proposition \ref{prop bound mod symb}.

By the Mellin inversion formula we obtain 
\[\sum_{\substack{ (c,N)=u}} \sumst_{\substack{a\mods c }} \langle a/c \rangle^n \varphi_\Delta\left(\frac{c}{X}\right)=\frac{1}{2\pi i}\int_{(2+\varepsilon)}\widehat{\varphi_\Delta}(s)M_{u}^{(n)}(s/2)X^s\, \dd s.\]

We shift the contour as far as possible to the left to a rectangle with the corners $1+2\theta+\varepsilon\pm iT$, $2+\varepsilon\pm iT$ for $T\rightarrow \infty$, and obtain 
\begin{equation}\label{eq proof contour integration 1}
 \frac{1}{2\pi i}\int_{1+2\theta+\varepsilon-iT}^{1+2\theta+\varepsilon+iT}\widehat{\varphi_\Delta}(s)M_{u}^{(n)}(s/2)X^s\, \dd s+R(T)+\res_{s=2}(\widehat{\varphi_\Delta}(s)M_{u}^{(n)}(s/2)X^s), 
\end{equation}
where $R(T)$ consists of the remaining integrals from the contour shift. 

We first consider the main term given by the residue. It is $X^2$ times a polynomial $\tilde P_{n,v}(x)$ in $\log(X)$ coming from the Taylor expansion of $X^s$ at $s=2$
$$X^s=X^2 +\sum_{k\geq 1} \frac{\log (X)^kX^2}{k!}(s-2)^k.$$ 

The degree of $\tilde P_{n,v}(x)$ is determined by the order of the pole of $M_{u}^{(n)}$ at $s=1$. By Theorem \ref{thm pole order of M_ab^n} this pole order equals $\tfrac n2 +1$ for $n$ even, giving a polynomial of degree $\tfrac n2$.
For $n$ odd the degree of $\tilde P_{n,v}(x)$ is bounded by $\lfloor \frac n2 \rfloor-1$. For $u=N$ the generating series $M_{N}^{(n)}$ vanishes identically, implying $\tilde P_{n,v}(x)=0$.
Furthermore, the coefficients of $\tilde P_{n,v}(x)$ are of the form $\frac{C}{w\prod_{\substack{p|q\\p\nmid D}}(1+\frac1p)}$ with respective constants $C$ independent of $q$ and $w$, allowing us to write 
$$\tilde P_{n,v}(x)=\frac 1{w\prod_{\substack{p|q\\p\nmid D}}(1+\frac1p)} P_{n,v}(x).$$
For $n$ even, we compute the leading coefficient of $P_{n,v}$ from the coefficient given in Theorem \ref{thm pole order of M_ab^n}. It carries three additional factors: $2^{1+n/2}$ from the change of variables $s\mapsto s/2$ in the pole of order $\frac n2+1$, $\frac12$ from $\widehat{\varphi_\Delta}(2)$, and $\frac{1}{(n/2)!}$ from the Taylor expansion of $X^s$ at $s=2$.

In the analysis of the error term we first consider $R(T)$ in \eqref{eq proof contour integration 1}, consisting of the remaining integrals appearing when shifting the contour. More precisely 
\[R(T)=\int_{2+\varepsilon-iT}^{1+2\theta+\varepsilon-iT}+\int_{1+2\theta+\varepsilon+iT}^{2+\varepsilon+iT}+\int_{2+\varepsilon-i\infty}^{2+\varepsilon-iT}+\int_{2+\varepsilon+iT}^{2+\varepsilon+i\infty}\left(\widehat{\varphi_\Delta}(s)M_{u}^{(n)}(s/2)X^s\, \dd s\right).\]
 Writing $s=\sigma+it$ and using the bounds from Lemma \ref{Bound mellin trafo} and Proposition \ref{prop bound M_u on vertical lines} we have for any $m\in \RR$ 
$$\widehat{\varphi_\Delta}(s)M_{u}^{(n)}(s/2)X^s\ll \frac{1}{\vert s +1\vert ^m}(1+|t|)^{1/2}\left(\sqrt{\frac{N}{u}}X\right)^{m\beta -\beta+\sigma}.$$
With $s$ in the range of $R(T)$, it is clear that for $T\rightarrow \infty$ we have $R(T)\rightarrow 0$.  
For the integral in \eqref{eq proof contour integration 1} we obtain 
\[\ll \int_{1+2\theta+\varepsilon-iT}^{1+2\theta+\varepsilon+iT}\frac{1}{\vert s +1\vert ^m}(1+|t|)^{1/2}\left(\sqrt{\frac{N}{u}}X\right)^{m\beta -\beta+\sigma}\, \dd s,\]
where the implied constant is independent of $q$. We choose $m=3/2+\delta$ for $\delta>0$ small to guarantee the convergence of the integral. Then the integral is bounded by  
$$\left(\sqrt{\frac{N}{u}}X\right)^{1+2\theta+\beta/2 +\beta \delta +\varepsilon}.$$
To optimize the error term, this should be the same size as the error from the smooth cut off $\left(\sqrt{\frac{N}{u}}X\right)^{-\beta} X^2 \log(X)^n$. To match the exponents of $X$ we choose $\beta=\frac{2}{3}(1-2\theta)$, yielding the error term $O\left(\left(\sqrt{\frac{N}{u}}X\right)^{2-\frac{2}{3}(1-2\theta)+\varepsilon}\log(X)^n\right)$
and proving the claim.
\end{proof}

\begin{rem}
In a similar manner one can give an explicit formula for the second coefficient of  $P_{n,v}$ for all even moments and all three coefficients of the fourth moment for $vw=N$ using the explicit formulae given in Theorem \ref{thm pole order of M_ab^n} and Theorem \ref{thm singular part fourth mom} respectively. 

For $n=2$ this should be compared to the findings in \cite{PetRis}, Cor. 8.2, where the coefficients for the second moment are calculated explicitly.  Note that they write $\log(X\frac N u)$ instead of $\log X+\log {\frac Nu}$. In their Section 8.2.1 they compute the constant term in the singular expansion of the Eisenstein series at $1/u$ explicitly for $f$ a newform by relating it to $L(\sym ^2 f,1)$.
\end{rem}

\begin{rem}
 Using Lemma \ref{lem formula for constant fourier coeff petris two cusps} and Theorem \ref{thm pole order of psi_ab}, it follows that $L^{(n)}_{\mathfrak{ab}}(s)$ has a pole at $s=1$ of order $\frac{n}{2}+1$ if $n$ is even. For $n$ odd the pole is of order $\lfloor \frac n2\rfloor +1$ if $\mathfrak{a}\neq \mathfrak{b}$ and
 $\int_{\mathfrak{a}}^\mathfrak{b}\Re(f(z)\, \dd z)\neq 0$. In the case $\mathfrak{a}=\mathfrak{b}$ we have $L^{(n)}_\mathfrak{aa}(s)=0$ for $n$ odd.
Furthermore it is straightforward to compute the first coefficient in the singular expansion of $L_\mathfrak{ab}^{(n)}(s)$ for all $n$, matching \cite{PetRis}, Thm. 6.5, where this coefficient is computed for the even case. For $n$ even one may also compute the second coefficient. Note that in the case of $\mathfrak{a}\neq \mathfrak{b}$ the leading term of $\Psi^{(n-2)}_{\mathfrak{ab}}(s)$ contributes to the second coefficient in the singular expansion. One may then prove a statement similar to Theorem \ref{thm main general cusp}, which resembles \cite{PetRis}, Rem. 7.6.  
\end{rem}

Before treating general moments with squarefree denominators, we compute the number of terms in the average, which corresponds to the case $n=0$.

\begin{prop}\label{prop squarefree zero moment}
We have
    $$\sum_{\substack{c\leq X\\ c \text{ squarefree}}}\sumst_{a\mods c}1=\frac{X^2}{\zeta(2)}\frac{3}{\pi^2}\prod_p\left(1+\frac{1}{(p-1)(p+1)^2}\right)+O(X^{3/2}\log X).$$
\end{prop}

\begin{proof}
    We use the identities $\mu^2(c)=\sum_{d^2|c}\mu(d)$ and $\varphi(c)=c\sum_{e|c}\frac{\mu(e)}{e}$, switch the orders of summations and obtain 
\begin{align*}
    \sum_{c\leq X}\mu^2(c)\varphi(c)
    &=\sum_{d\leq \sqrt{X}}\mu(d) \sum_{\substack{c\leq X\\ c\equiv 0\mods {d^2}}}\varphi (c) \\
 &=\sum_{d\leq \sqrt{X}}\mu(d) \sum_{e\leq X}\frac{\mu(e)}{e} \!\!\sum_{\substack{c\leq X\\ c\equiv 0\mods {\frac{d^2e}{(d,e)}}}}\!\!c \\
&=\frac{X^2}{2} \sum_{d\leq \sqrt{X}}\frac{\mu(d)}{d^2} \sum_{e\leq X}\frac{\mu(e)(d,e)}{e^2} +O(X^{3/2}\log X) \\
&=\frac{X^2}{2} \sum_{d=1}^\infty\sum_{e=1}^\infty\frac{\mu(d)\mu(e)(d,e)}{d^2e^2}  +O(X^{3/2}\log X) 
\end{align*}
The remaining function in $(d,e)$ is multiplicative, i.e. for $(d_1e_1,d_2e_2)=1$ we have 
$$\frac{\mu(d_1)\mu(e_1)(d_1,e_1)}{d_1^2e_1^2} \, \frac{\mu(d_2)\mu(e_2)(d_2,e_2)}{d_2^2e_2^2} =\frac{\mu(d_1d_2)\mu(e_1e_2)(d_1d_2,e_1e_2)}{(d_1d_2)^2(e_1e_2)^2}.$$
We therefore write the double sum as an Euler product
$$\prod_p\left(1-\frac{2}{p^2}+\frac{1}{p^3}\right)=\prod_p\left(1-\frac{1}{p^2}\right)^2\left(1+\frac{1}{(p-1)(p+1)^2}\right).$$
Recognizing $\zeta(2)$ and using $\zeta(2)=\frac{\pi^2}{6}$ gives the claim. 
\end{proof}

\begin{thm}\label{thm squarefree moments}
Let $D$ be squarefree and $f\in S_2(\GammaD)$ be a newform. Then for $n\geq 0$ and every $\varepsilon>0$ we have
 $$\sum_{\substack{c\leq X\\c \text{ squarefree}}}\sumst_{a\mods c}\langle a/c\rangle^n =P_n^{\sqf}(\log X)X^2 +O_{f,n,\varepsilon}\left(X^{2 -\frac{1}{3}(1-2\theta)+\varepsilon}\right),$$
where $P_n^{\sqf}(x)$ is a polynomial of degree $\frac{n}{2}$ for $n$ even and of degree at most $\lfloor \frac n2\rfloor-1$ for $n$ odd. The leading coefficient for even $n$ is given by 
    \begin{equation*}
    \frac{1}{\zeta(2)}\frac{3}{\pi^2} \prod_{p }\left(1+\frac{1}{(p-1)(p+1)^2}\right)\frac{n!}{(n/2)!2^{n/2}} \left( -\frac{16\pi^2 \|f\|_D^2 }{\volD}\right)^{n/2}.
    \end{equation*}  
\end{thm}

\begin{proof}
To simplify notation, we set 
\begin{equation*}
A_c=\sumst_{\substack{a \mods c }}\langle a/c\rangle ^n.\end{equation*}
From Proposition \ref{prop bound mod symb} we obtain \begin{equation}A_c\ll \vert \log(c)\vert ^nc+1.\label{eq bound sum mod symb}\end{equation}
Using the identity $$\mu^2(c)=\sum_{\substack{d^2\mid c}}\mu(d),$$ we obtain
\begin{align*}
   \sum_{\substack{c\leq X}}\mu^2(c)A_c =\sum_{c\leq X}\sum_{d^2\mid c}\mu(d)A_c =\sum_{d\leq X^{1/2}}\mu(d)\sum_{\substack{c\leq X \\ c\equiv 0\mods {d^2}}}A_c.
\end{align*}
We split the summation over $d$ into two ranges, $d\leq X^\eta$ and $X^\eta < d\leq X^{1/2}$, with $\eta>0$ to be chosen later. 

For the second range, using the trivial bound \eqref{eq bound sum mod symb}, we obtain
\begin{align*}
    \sum_{\substack{X^\eta < d\leq X^{1/2}}}\mu(d)\sum_{c\leq \frac X{d^2}}A_{d^2c}&\ll \sum_{X^\eta < d\leq X^{1/2}}\sum_{c\leq \frac{X}{d^2}}(\log X)^{n}X \\
    &\ll (\log{X})^nX^2\sum_{X^\eta < d\leq X^{1/2}}\frac{1}{d^2}\\
    &\ll X^{2-\eta+\varepsilon}.
\end{align*}

For the first range, we need to encode the condition $c\equiv 0\mods {d^2}$ as a condition on $(c,N)$ for a suitable $N$. Choosing $N=D\frac{d^2}{(d,D)}$ and grouping the sum over $c$ by their respective greatest common divisor with $N$ yields

\begin{align*}
      \sum_{d\leq X^{\eta}}\mu(d)\sum_{\substack{c\leq X \\ c\equiv 0\mods {d^2}}}A_c&= \sum_{d\leq X^{\eta}}\mu(d) \sum_{\substack{u|D\frac{d^2}{(d,D)}\\d^2|u}}\sum_{\substack{c\leq X \\\left(c,D\frac{d^2}{(d,D)}\right)=u}}A_c \\
    &=\sum_{d\leq X^{\eta}}\mu(d) \sum_{\substack{v|D\\(d,D)\mid v}}\sum_{\substack{c\leq X \\ \left(c,\frac{Dd^2}{(d,D)}\right)=\frac{d^2}{(d,D)}v}}A_c.
\end{align*}
To apply Theorem \ref{thm main general cusp} with $q=w=\frac{d^2}{(d,D)}$ to the innermost sum, we need $$\left(v\frac{d^2}{(d,D)}, \frac{D\frac{d^2}{(d,D)}}{v\frac{d^2}{(d,D)}}\right)=1.$$ This is satisfied since $(d,D)\mid v$. Therefore,

\begin{align*}
    \sum_{\substack{c\leq X \\ \left(c,\frac{Dd^2}{(d,D)}\right)=\frac{d^2}{(d,D)}v}}A_c= \frac{(d,D)}{d^2\prod_{\substack{p\mid \frac{d}{(d,D)}}}(1+\frac1p)}  P_{n,v}(\log(X))X^2 +O\left(X^{2-\frac{2}{3}(1-2\theta)+\varepsilon}\right),
\end{align*}
where the polynomial $P_{n,v}$ and the implied constant in the error term are independent of $q$ and $w$, and hence of $d$. This allows us to interchange the summations, which gives

\begin{align*}
&\sum_{d\leq X^{\eta}}\mu(d) \sum_{\substack{v|D\\(d,D)|v}}\sum_{\substack{c\leq X \\ \left(c,\frac{Dd^2}{(d,D)}\right)=\frac{d^2}{(d,D)}v}}A_c \\
&= \sum_{v|D}P_{n,v}(\log X)X^2 \sum_{\substack{d\leq X^{\eta}\\(d,\frac Dv)=1}}\mu(d)\frac{(d,D)}{d^2\prod_{\substack{p\mid \frac{d}{(d,D)}}}(1+\frac1p)}+\sum_{v\mid D}\sum_{\substack{d\leq X^\eta\\(d,\frac Dv)=1}}O\big(X^{2-\frac{2}{3}(1-2\theta)+\varepsilon}\big).
\end{align*}
We evaluate 
\begin{align*}
  \sum_{\substack{d\leq X^{\eta}\\(d,\frac Dv)=1}}\frac{\mu(d) (d,D)}{d^2\prod_{\substack{p\mid \frac{d}{(d,D)}}}(1+\frac1p)} 
    &=\prod_{p\nmid D}\left(1-\frac{1}{p(p+1)}\right)\prod_{p\mid v}\left(1-\frac1p\right)+O\left(X^{-\eta}\right) \\
   & =\frac{1}{\zeta(2)}C_{D,v}+O(X^{-\eta}),
\end{align*}
where
\begin{equation}\label{eq explicit correction factor}    
C_{D,v}=\prod_{p\nmid D}\left(1+\frac{1}{(p-1)(p+1)^2}\right)\prod_{p\mid D}\left(1+\frac1{p}\right)^{-1}\prod_{p\mid \frac Dv}\left(1-\frac1{p}\right)^{-1}.
\end{equation}
To balance the error terms, 
we choose $\eta=\frac{1}{3}(1-2\theta)$.
Combining the estimates for both ranges proves the claimed asymptotics.

To calculate the leading coefficient we note that 
$$P_n^{\sqf}=\frac{1}{\zeta(2)}\sum_{v|D}C_{D,v}P_{n,v}.$$
Since $D$ is squarefree we have
$$\sum_{v|D}\prod_{p\mid \frac Dv}\left(1-\frac1{p}\right)^{-1} \frac{D}{v} =\sum_{v|D}\frac{v^2}{\varphi(v)}=\prod_{p\mid D}\left(1+\frac{p^2}{p-1}\right).$$
The factors at primes dividing $D$ therefore equal $$\prod_{p\mid D}\left(1+\frac{1}{(p-1)(p+1)^2}\right)^{-1}\left(1+\frac1{p}\right)^{-1}\left(1+\frac{p^2}{p-1}\right)=D\prod_{p|D}\left(1+\frac{1}{p}\right)=\frac{3}{\pi}\volD,$$
from which the claimed expression for the leading coefficient follows. 

The claim for $n=0$ follows from Proposition \ref{prop squarefree zero moment}.
\end{proof}

Recall that, by the conjecture of Mazur and Rubin, the mean is expected to be zero and the variance to be
$$C_f=-\frac{6}{\pi^2}\prod_{p\mid D}\left(1+\frac1p\right)^{-1}L(\sym^2f,1).$$
The mean vanishes, since by Theorem \ref{thm squarefree moments} the first moment has no main term. For the variance, we note that by \cite{PetRis}, (8.6),
\begin{equation}    \label{eq transformation C_f}
-\frac{16\pi^2\|f\|_D^2}{\volD}=-\frac{6\,L(\sym^2f,1)}{\pi^2\prod_{p\mid D}\left(1+\frac1p\right)}=C_f.\end{equation}
Combining Proposition \ref{prop squarefree zero moment} and Theorem \ref{thm squarefree moments}, the variance therefore agrees with $C_f$.

Finally, we deduce the normal distribution of modular symbols with squarefree denominators. 

\begin{proof}[Proof of Theorem \ref{thm main normal distribution on squarefree denominators}]
We need to show that the moments appropriately normalized agree with the normal distribution, i.e. as $X\rightarrow \infty$ we have
\begin{align} \label{eq wanted for normal distribution}
    \frac{\sum_{\substack{c\leq X\\c \text{ squarefree}}}\sumst_{a\mods c}\left(\frac{\langle a/c\rangle }{\sqrt{\log c}}\right)^n}{\sum_{\substack{c\leq X\\c \text{ squarefree}}}\sumst_{a\mods c}} \rightarrow \delta_{2\NN}(n) C_f^{\frac n2}\frac{n!}{(n/2)!2^{n/2}}.
\end{align}

To calculate the numerator, we denote
$$S_X=\sum_{c\leq X}\sumst_{a\bmod c}\mu(c)^2\langle a/c\rangle^n.$$
By Theorem \ref{thm squarefree moments} there exists $\delta>0$ such that
$$S_X=P_n^{\sqf}(\log X)X^2+O\big(X^{2-\delta}\big).$$
By summation by parts we obtain 
\begin{align*}
    &\sum_{\substack{c\leq X\\c \text{ squarefree}}}\sumst_{a\mods c}\left(\frac{\langle a/c\rangle }{\sqrt{\log c}}\right)^n =S_X\frac{1}{(\log X)^{n/2}} +\frac{n}{2}\int_2^X S_t \frac{(\log t)^{-n/2-1}}{t}\dd t \\
   &\qquad = \frac{P^{\sqf}_{n}(\log X)}{(\log X)^{n/2}}X^2+\frac{n}{2} \int_2^X  \frac{P^{\sqf}_{n}(\log t)}{(\log t)^{n/2+1}}t \, \dd t +O(X^{2-\delta}) \\
    &\qquad =  \delta_{2\NN}(n)\frac{X^2}{\zeta(2)}\frac{3}{\pi^2} \prod_{p }\left(1+\tfrac{1}{(p-1)(p+1)^2}\right)\frac{n!}{(n/2)!2^{n/2}} \left( -\frac{16\pi^2 \|f\|_D^2 }{\volD}\right)^{n/2}\!\! +O\left(\frac{X^{2}}{\log X}\right). 
\end{align*}
Here we have used that $P_n^{\sqf}$ is a polynomial of degree $\frac n2$ for $n$ even and of degree at most $\lfloor \frac n2\rfloor-1$ for $n$ odd. Hence the integral, as well as all terms of $P_n^{\sqf}$ except the leading term for even $n$, contribute only $O(\frac{X^2}{\log X})$. 

Together with Proposition \ref{prop squarefree zero moment} and \eqref{eq transformation C_f} this shows the wanted asymptotic behaviour stated in \eqref{eq wanted for normal distribution}. 
Normal distribution then follows from a classical result due to Fréchet and Shohat, see for example \cite{Loeve}, 11.4.C.
\end{proof}

 \printbibliography
 \end{document}